\documentclass[11pt,reqno]{amsart}
\usepackage[T1]{fontenc}
\usepackage{lmodern,amsmath,amscd,amssymb,amsthm,mathtools,mathrsfs,enumerate,microtype}
\usepackage[letterpaper,textwidth=6.13in,textheight=8.65in,centering,headheight=14pt,headsep=16pt]{geometry}
\usepackage{xcolor}
\definecolor{linkink}{RGB}{23,65,93}
\usepackage[unicode,bookmarksnumbered=true,colorlinks=true,linkcolor=linkink,citecolor=linkink,urlcolor=linkink]{hyperref}
\hypersetup{pdftitle={A Sum Formula for Higher Fitting Ideals and Its Arithmetic Applications},
pdfauthor={Cristian D. Popescu and Wei Yin},pdfsubject={Iwasawa modules, the algebraic higher Coates-Sinnott conjecture over global fields, and minus class groups}}
\usepackage{bookmark}
\newcommand{\Z}{\mathbb Z}
\newcommand{\Q}{\mathbb Q}
\newcommand{\Zp}{\mathbb Z_p}
\newcommand{\Qp}{\mathbb Q_p}

\newcommand{\Cp}{\mathbb C_p}
\newcommand{\OKS}{\mathcal O_{K,S}}
\newcommand{\Kc}{\mathcal K}
\newcommand{\GG}{\mathcal G}
\newcommand{\et}{\mathrm{\acute{e}t}}
\newcommand{\Nm}{\mathrm N}
\newcommand{\cM}{\mathcal M}
\newcommand{\XS}{\mathfrak X_S}

\newcommand{\Gm}{\Gamma_K}

\newcommand{\tors}{\mathrm{tors}}
\DeclareMathOperator{\Fitt}{Fitt}

\DeclareMathOperator{\Ann}{Ann}
\DeclareMathOperator{\Gal}{Gal}
\DeclareMathOperator{\pd}{pd}

\DeclareMathOperator{\Hom}{Hom}
\DeclareMathOperator{\Ext}{Ext}

\DeclareMathOperator{\Cl}{Cl}
\DeclareMathOperator{\Sel}{Sel}

\DeclareMathOperator{\GL}{GL}

\newcommand{\sref}[1]{\S\ref{#1}}

\theoremstyle{plain}
\newtheorem{theorem}{Theorem}[section]
\newtheorem{proposition}[theorem]{Proposition}
\newtheorem{corollary}[theorem]{Corollary}
\newtheorem{lemma}[theorem]{Lemma}
\newtheorem{conjecture}[theorem]{Conjecture}
\newtheorem*{observation}{Observation}
\newtheorem*{specialcase}{Corollary}
\theoremstyle{definition}
\newtheorem{definition}[theorem]{Definition}
\newtheorem{example}[theorem]{Example}
\theoremstyle{remark}

\numberwithin{equation}{section}
\allowdisplaybreaks[2]
\title[A sum formula for higher Fitting ideals]{A Sum Formula for Higher Fitting Ideals\\
and Its Arithmetic Applications}
\author[C. D. Popescu]{Cristian D. Popescu}
\author[W. Yin]{Wei Yin}

\AtEndDocument{\bigskip{\footnotesize
		\noindent
		\textsc{Cristian D. Popescu. University of California, San Diego,  Department of Mathematics 0112, 9500 Gilman Drive, La Jolla, CA, 92093,  USA.}
		
		\textit{E-mail address}: \texttt{cpopescu@ucsd.edu}
		\par
		\addvspace{\medskipamount}
		\noindent
		\textsc{Wei Yin. Shanghai Institute for Mathematics and Interdisciplinary             Sciences (SIMIS), Shanghai 200433, China. \quad   Center for Mathematics and Interdisciplinary Sciences, Fudan University, Shanghai 200433, China.}
		
		\textit{E-mail address}: \texttt{weiyin101@simis.cn}
}}

\begin{document}

\begin{abstract}
We prove a sum formula for higher Fitting ideals over a commutative
Noetherian ring. Under suitable hypotheses on a family of surjections
with cyclic kernels, an equality of initial Fitting ideals implies
the corresponding equality at every higher index.

For abelian CM-extensions of totally real number fields, we apply
this result over the Iwasawa algebra and deduce the algebraic higher
Coates--Sinnott conjecture by Tate twisting and co-descent. For a fixed
odd prime $p$ and under the usual $\mu=0$ hypothesis, one finite set
of auxiliary primes suffices for all layers of the cyclotomic tower,
all twists $n\geq2$ and all Fitting indices. We also prove a Selmer
module analogue without the hypothesis on $\mu$.

For finite abelian extensions of global function fields we prove
the analogous formula and determine the least number of auxiliary
primes that suffice simultaneously for all $n\geq2$, all Fitting
indices and all coefficient primes away from the characteristic.

For an abelian CM-extension $K/F$ of a totally real number field, we
also express the higher Fitting ideals of the minus part of the
$p$-primary class group of $K$ as sums of those of ray class groups.
If $\mu_p\subseteq K$, we impose a ramification hypothesis. At index
zero we obtain an explicit formula by applying the theorem of Atsuta
and Kataoka.
\end{abstract}
\maketitle

\section{Introduction}\label{sec:intro}

One of the questions concerning the special values of $L$-functions
is how much information they give us about the Galois module structure
of the \'etale cohomology groups of rings of $S$-integers. The refined
Coates--Sinnott conjecture describes the initial Fitting ideal in
degree two. In this description one introduces auxiliary primes to
smooth the equivariant $L$-function. Do the same primes suffice for
the entire Fitting filtration?

The main result of this paper is a purely algebraic theorem which
allows us to answer this question. In our applications $A$ is the
module whose Fitting ideals we wish to determine, and $P_i$ is
obtained by imposing an auxiliary condition at a single prime.

\begin{theorem}[Sum formula]\label{thm:intro-sum}
Let $R$ be a commutative Noetherian ring with total ring of fractions
$Q$. Let $(P_i\twoheadrightarrow A)_{i\in I}$ be a nonempty family
of surjections of finitely generated $R$-modules with cyclic kernels,
possibly zero. Suppose that $\pd_R(P_i)\leq1$ and $P_i\otimes_R Q=0$
for every $i\in I$. If
\[
             \Fitt_R^0(A)=\sum_{i\in I}\Fitt_R^0(P_i),
\]
then the same family satisfies
\[
             \Fitt_R^r(A)=\sum_{i\in I}\Fitt_R^r(P_i)
             \qquad\text{for every }r\geq1.
\]
\end{theorem}

\begin{samepage}
The surjections give one inclusion. For the converse, we use the
equality at index zero to choose presentations of several $P_i$
simultaneously. Locally these are obtained by adjoining different
columns to a common presentation matrix of $A$. A single change of
basis then allows us to compare the minors defining the higher
Fitting ideals (see Theorem~\ref{thm:proposed}).
\end{samepage}

In particular, any subfamily which suffices at index zero suffices
at every index. This observation is useful when we wish to choose
the auxiliary primes independently of the layer of a cyclotomic
tower, the Tate twist or even the coefficient prime. We describe
the arithmetic consequences in turn.

\smallskip
\noindent\emph{Iwasawa modules.}
Let $K/F$ be a finite abelian CM-extension of a totally real number
field with Galois group $G$. Let $p$ be an odd prime and let $S$ be
a finite set of places of $F$ containing the infinite primes and the
primes ramified in $K/F$. We adjoin the primes above $p$ to $S$ if
necessary. Write $\mathcal V$ for the set of finite primes of $F$
outside $S$. Let $T$ run through the finite nonempty subsets of
$\mathcal V$.

An example of the arithmetic information contained in the higher
Fitting ideals is provided by Kurihara \cite[Theorem~0.1]{KuCM}.
Assuming that $p\nmid[K:F]$ and that the cyclotomic $\mu$-invariant
$\mu_K$ of $K$ vanishes, he identified the higher Fitting ideals of
certain odd character components of the $p$-primary class group of
$K$ with higher Stickelberger ideals. He subsequently studied the
corresponding problem for Iwasawa modules by means of Kolyvagin
systems of Gauss sum type \cite{KuIw}. Here we allow $p$ to divide
$[K:F]$. We ask how to recover the higher Fitting ideals of an
Iwasawa module from those of the Tate modules obtained by varying $T$.

Let $\Kc$ be the cyclotomic $\Zp$-extension of $K$ and
$\Gm=\Gal(\Kc/K)$. Suppose first that $\mu_p\subseteq K$ and $\mu_K=0$.
Let $j$ denote complex conjugation and put
\[
 e_1=(1-j)/2,\qquad \Lambda=e_1\Zp[[\Gal(\Kc/F)]],\qquad
 V_T=T_p(\cM^{\Kc}_{S,T})^-,\qquad V_v=V_{\{v\}}.
\]
Greither and Popescu \cite[Theorems~4.6 and~5.6]{GP} proved that
the minus Tate module $V_T$ of their abstract $1$-motive has
projective dimension at most one over $\Lambda$ and that
\[
             \Fitt_\Lambda^0(V_T)=(\Theta_{S,T,\Kc/F}(0)).
\]
The second assertion is their equivariant main conjecture. In this
formula the set $T$ occurs both in the modulus of the $1$-motive
and in the Euler factors modifying the $L$-function. We wish to
remove the dependence on $T$ on the algebraic side.

Let $\XS$ be the Galois group over $\Kc$ of the maximal abelian
pro-$p$ extension of $\Kc$ unramified outside $S$. Put
$\mathcal Y_1=(\XS^+)^*(1)$, where the star denotes the
contragredient $\Zp$-linear dual. For $v\in\mathcal V$ let
$\sigma_v$ be arithmetic Frobenius in $\Gal(\Kc/F)$ and put
$d_v=e_1(1-(\Nm v)\sigma_v^{-1})$. The exact sequence of Greither
and Popescu recalled in \sref{sec:iw} gives
\[
 0\longrightarrow\Zp(1)\longrightarrow\Lambda/(d_v)
   \longrightarrow V_v\longrightarrow\mathcal Y_1\longrightarrow0.
\]
Thus $V_v$ maps onto $\mathcal Y_1$ with cyclic kernel. The $d_v$
generate $\Ann_\Lambda(\Zp(1))$, and finitely many of them suffice.

\begin{corollary}[Iwasawa modules, Theorem~\ref{thm:infinite}]
\label{cor:intro-iw}
Let $\mathcal V_*\subseteq\mathcal V$ be any nonempty set for which
the $d_v$, $v\in\mathcal V_*$, generate $\Ann_\Lambda(\Zp(1))$.
Then, for every $r\geq0$,
\[
 \Fitt_\Lambda^r(\mathcal Y_1)
   =\sum_{v\in\mathcal V_*}\Fitt_\Lambda^r(V_v)
   =\sum_T\Fitt_\Lambda^r(V_T).
\]
\end{corollary}

Here the main point is to prove the equality at index zero. We
compare the effect of smoothing at two distinct primes $v$ and $w$,
first separately and then together. We obtain
\[
 d_w\Fitt_\Lambda^0(V_v)=\Fitt_\Lambda^0(V_{\{v,w\}})
                         =d_v\Fitt_\Lambda^0(V_w).
\]
This identity allows us to reduce the proof to the cancellation of
a single non-zero-divisor $d_v$. Theorem~\ref{thm:intro-sum} then
gives the equality at every higher index.

\smallskip
\noindent\emph{The algebraic higher Coates--Sinnott conjecture.}
We return to an arbitrary $K$ as above and assume that the cyclotomic
$\mu$-invariant of $\widetilde K=K(\mu_p)$ vanishes. For $n\geq2$ put
\[
 R=\Zp[G],\qquad e_n=\tfrac12(1+(-1)^nj),\qquad R_n=e_nR.
\]
The modules we shall be concerned with are
\[
 W_n(K)=H^1_{\et}(\OKS[1/p],\Zp(n))_{\tors},
 \qquad A_{K,n}=e_n H^2_{\et}(\OKS[1/p],\Zp(n)).
\]
Write $C_K=\Ann_R(W_n(K))$, suppressing $n$ from the notation.
The cohomological formulation of the Coates--Sinnott conjecture
\cite{CS,Po} predicts that $C_K\,\Theta_{S,K/F}(1-n)$ annihilates
$H^2_{\et}(\OKS[1/p],\Zp(n))$. Greither and Popescu
\cite[Theorem~6.11]{GP} proved the refined equality
\begin{equation}\label{eq:refinedintro}
 C_K\,\Theta_{S,K/F}(1-n)=\Fitt_{R_n}^0(A_{K,n}).
\end{equation}

Put $P_{T,n}=(V_T(n-1))_{\Gm}$ and $P_{v,n}=P_{\{v\},n}$. If
$\mu_p\not\subseteq K$, we form the twists over $\widetilde K$
and then descend to $K$ as in \sref{sec:twists}. The smoothing
factors $\delta_{v,K/F}(1-n)$ generate $C_K$, whereas each smoothed
value $\delta_{v,K/F}(1-n)\Theta_{S,K/F}(1-n)$ generates the initial
Fitting ideal of $P_{v,n}$ over $R_n$. Thus \eqref{eq:refinedintro}
can be written as a sum of initial Fitting ideals. We prove that
this sum formula holds at every index.

\begin{corollary}[Algebraic higher Coates--Sinnott conjecture,
Theorem~\ref{thm:full}]\label{cor:intro-cs}
There exists a finite nonempty set $\mathcal V_*\subseteq\mathcal V$
such that, for every $n\geq2$ and $r\geq0$,
\begin{equation}\label{eq:fullintro}
 \Fitt_{R_n}^r(A_{K,n})
   =\sum_{v\in\mathcal V_*}\Fitt_{R_n}^r(P_{v,n})
   =\sum_{v\in\mathcal V}\Fitt_{R_n}^r(P_{v,n})
   =\sum_T\Fitt_{R_n}^r(P_{T,n}).
\end{equation}
The same set $\mathcal V_*$ works with $K$ replaced by any finite
layer $K_m$ of $\Kc/K$.
\end{corollary}

Indeed, we choose $\mathcal V_*$ in Corollary~\ref{cor:intro-iw}
over $\widetilde K_\infty$ before twisting and taking coinvariants.
The twist by $n-1$ carries the minus component to the $e_n$-component.
On taking coinvariants, $\mathcal Y_1(n-1)$ gives $A_{K_m,n}$
and $V_T(n-1)$ gives $P_{T,n}(K_m)$. Since higher Fitting ideals
commute with base change, the same primes work throughout the tower.

At a fixed layer and for a fixed twist one can choose the primes
using only the torsion in degree one. By Corollary~\ref{cor:choice},
it suffices that the corresponding smoothing factors generate
$e_n C_K$ over $R_n$. More generally, any nonempty set of primes
giving the first equality in \eqref{eq:fullintro} for $r=0$ gives
it for all $r$ by Theorem~\ref{thm:intro-sum}.

The algebraic and analytic formulations of the higher Coates--Sinnott
conjecture appeared in the second author's dissertation \cite{Y}.
To explain the difficulty in passing to higher indices, suppose
that $\mu_p\subseteq K$. For a fixed $r\geq1$, denote by $X$ the
sum over all $v\in\mathcal V$ in \eqref{eq:fullintro} and by $Y$ the
ideal on the left. The argument of \cite{Y}, using the four-term
exact sequences of Proposition~\ref{prop:finite}, gives
$(e_nC_K)Y=(e_nC_K)X$ (see Proposition~\ref{prop:weighted}).
On the component associated to the $n$-th power of the
Teichm\"uller character, $e_nC_K$ need not be principal, and
cancellation of this ideal is not justified in general. The
simultaneous presentations in Theorem~\ref{thm:intro-sum} give
$X=Y$ directly.

The equality \eqref{eq:fullintro} proves the algebraic conjecture.
The analytic conjecture seeks a description of the left hand side
in terms of special values. One way to approach it is to describe
the individual summands on the right. In \sref{sec:analytic3} we recall the
higher equivariant main conjecture proposed by Popescu, Snellman
and Stone \cite{PSS} for the untwisted modules $V_T$. It is
formulated in terms of Kolyvagin derivatives, for which we follow
Kurihara \cite[\S8]{Ku}. We explain the effect of Tate twisting in
Proposition~\ref{prop:analytic-twist}. The implication for the
analytic higher Coates--Sinnott conjecture and the limitations of
this approach are discussed in \sref{sec:analytic4}.

\smallskip
\noindent\emph{Selmer modules.}
Gambheera and Popescu \cite[Theorems~6.30 and~7.16]{GaP} proved
an equivariant main conjecture for Selmer modules and deduced
\eqref{eq:refinedintro} without any assumption on $\mu$.
This gives another family to which Theorem~\ref{thm:intro-sum}
applies. With the conventions of Appendix~\ref{sec:selmer}, put
\[
 L_T=\bigl(\Sel_S^T(\Kc)_p^-(n-1)\bigr)_{\Gm},
 \qquad L_v=L_{\{v\}}.
\]
It is the dual $L_v^\vee$ which maps onto $A_{K,n}$ with cyclic
kernel. The two modules $L_v$ and $L_v^\vee$ have the same Fitting
ideals at every index.

\begin{corollary}[Selmer modules, Theorem~\ref{thm:selfull}]
\label{cor:intro-sel}
For every $n\geq2$ and $r\geq0$, without any assumption on $\mu$,
\[
 \Fitt_{R_n}^r(A_{K,n})
   =\sum_{v\in\mathcal V}\Fitt_{R_n}^r(L_v)
   =\sum_T\Fitt_{R_n}^r(L_T).
\]
\end{corollary}

\smallskip
\noindent\emph{The function field case.}
Now let $K/F$ be a finite abelian extension of global function fields,
with Galois group $G$ and exact fields of constants $\mathbb F_{q^c}$
and $\mathbb F_q$, respectively. Let $S$ be a finite nonempty set of
primes of $F$ containing the ramified primes. In this case the equality
of initial Fitting ideals is due to Dodge and Popescu
\cite[Theorem~1.8]{DP}. The modules used for smoothing are obtained
from the Picard $1$-motives studied by Greither and Popescu \cite{GPpic}.

Put $\Gamma=\Gal(K\overline{\mathbb F}_q/K)$ and let
$H=\Gal(K/F\mathbb F_{q^c})$ be the geometric Galois group. For
a prime $\ell\nmid q$ and $n\geq2$, write $R=\Z_\ell[G]$ and
$P_{v,n}=(T_\ell(\cM_{S,\{v\}})(n-1))_\Gamma$.

\begin{corollary}[Function fields, Theorem~\ref{thm:function-fields}]
\label{cor:intro-ff}
There exists a finite nonempty set $\mathcal V_0$ of primes outside
$S$ such that, for every $\ell\nmid q$, $n\geq2$ and $r\geq0$,
\[
 \Fitt_R^r\bigl(H^2_{\et}(\OKS,\Z_\ell(n))\bigr)
     =\sum_{v\in\mathcal V_0}\Fitt_R^r(P_{v,n}).
\]
If $H\ne1$, the least possible cardinality of $\mathcal V_0$ is
$d(H)+1$, where $d(H)$ is the least number of generators of $H$.
If $H=1$, one prime suffices precisely when there is a prime of
degree one outside $S$, and otherwise two are needed.
\end{corollary}

In particular, two primes are necessary and sufficient when $H$
is nontrivial and cyclic. In all cases the minimum is unchanged if
one fixes $n$ and requires the equality only at index zero for all
$\ell\nmid q$.

\smallskip
\noindent\emph{Ray class groups and the ordinary class group.}
We return to an abelian CM-extension $K/F$ of number fields as above.
For $n=1$ the role of $W_n(K)$ is played by
$W=\mu_{p^\infty}(K)$ of roots of unity of $p$-power order in $K$.
Put $R_1=e_1\Zp[G]$ and write $\Cl(K)_p^-$ and $\Cl^T(K)_p^-$ for
the minus parts of the $p$-primary class group and $T$-ray class
group, respectively. We make no assumption on $\mu$.

The distinction between a class group and its Pontryagin dual is
important here, since duality can change the initial Fitting ideal
\cite{GK}. Kurihara \cite[Conjecture~3.2 and Corollary~3.7]{KuClass}
proposed a formula for the initial Fitting ideal of the minus part
of the dual of the $T$-ray class group and deduced it from the
equivariant Tamagawa number conjecture. In their work on the
Brumer--Stark conjecture, Dasgupta and Kakde
\cite[Theorem~1.4]{DK} proved Kurihara's formula away from $2$.
For the translation to our convention on duals, see \cite[(1-2)]{AK}.

Atsuta and Kataoka \cite[Theorems~1.1 and~1.4]{AK} determined the
initial Fitting ideal of the minus part of the $T$-ray class group
itself, away from $2$, assuming the minus part of the equivariant
Tamagawa number conjecture, now proved by Dasgupta, Kakde and
Silliman \cite[Theorem~1]{DKS}. The local factors in their formula
involve the shifted Fitting ideals introduced by Kataoka \cite{Ka}
and used also by Greither, Kataoka and Kurihara \cite{GKK} in their
study of $p$-ramified Iwasawa modules.

For the $p$-part of the formula of Atsuta and Kataoka, the subgroup
of $K^\times$ consisting of elements congruent to $1$ at all primes
above $T$ must be free of $p$-torsion. If $\mu_p\subseteq K$, this
precludes taking $T=\varnothing$. Our sum formula allows us to remove
the ray condition by varying a single auxiliary prime, subject to
the following ramification hypothesis.

Let $\mathcal V$ now denote the finite primes of $F$ unramified in
$K/F$ and not lying above $p$. For a finite prime $u$ of $F$, let
$I_u$ and $D_u$ denote the inertia and decomposition groups at $u$.
When $\mu_p\subseteq K$, let $\omega$ be the Teichm\"uller character
of $G$.

\begin{corollary}[Minus class groups, Theorem~\ref{thm:ray}
and Corollary~\ref{cor:class}]\label{cor:intro-class}
If $\mu_p\subseteq K$, assume that $\omega|_{D_u}\ne1$ whenever
$p\mid\#I_u$. Then, for every $r\geq0$,
\[
 \Fitt_{R_1}^r(\Cl(K)_p^-)
    =\sum_{v\in\mathcal V}\Fitt_{R_1}^r(\Cl^{\{v\}}(K)_p^-).
\]
Combining this equality at index zero with the formula of Atsuta
and Kataoka gives
\[
 \Fitt_{R_1}^0(\Cl(K)_p^-)
    =\Ann_{R_1}(W)\,\mathfrak D_{K/F,p}\,\theta_{K/F}^-,
\]
where $\mathfrak D_{K/F,p}$ is the product of the local factors
of Atsuta and Kataoka and $\theta_{K/F}^-$ is formed from the
primitive $L$-values at zero, as in \sref{sec:ray}.
\end{corollary}

Consider the natural surjection
$\Cl^{\{v\}}(K)_p^-\twoheadrightarrow\Cl(K)_p^-$. Its
kernel is a quotient of $R_1/\delta_v R_1$, where
$\delta_v=e_1(1-(\Nm v)\sigma_v^{-1})$ and $\sigma_v$ is arithmetic
Frobenius in $G$. On each local factor of $R_1$ on which $W$
vanishes, we can choose $v$ so that this surjection is an
isomorphism. When $\mu_p\subseteq K$, it remains to consider the
Teichm\"uller component. The hypothesis on $D_u$ allows us to deduce
from \cite[Proposition~3.6]{AK} that the ray class groups have
projective dimension at most one on this component. We can then
apply Theorem~\ref{thm:intro-sum}.

In the formula of Atsuta and Kataoka the local factors at the
ramified primes are independent of $v$. As $v$ varies, the smoothing
factors $\delta_v$ generate $\Ann_{R_1}(W)$. If $\mu_p\not\subseteq K$,
this ideal is $R_1$
and the formula at index zero already follows from \cite{AK}
by taking $T=\varnothing$.

After the preliminaries in \sref{sec:prelim} and \sref{sec:iw}, we
compare the two formulations of the higher Coates--Sinnott conjecture
in \sref{sec:hcs}. We prove Theorem~\ref{thm:intro-sum} in
\sref{sec:alg} and give its arithmetic applications in \sref{sec:main}
and Appendix~\ref{sec:selmer}.

\section{Preliminaries}\label{sec:prelim}

\subsection{Group rings and character components}\label{sec:components}

Let $G$ be a finite abelian group. Write $\widehat G$ for its group
of $\Cp$-valued characters. Two characters are said to be equivalent
if they belong to the same orbit under
$\Gal(\overline{\Q}_p/\Qp)$. We denote by $\Zp[\chi]$ the ring obtained
by adjoining to $\Zp$ the values of $\chi$. For each orbit we fix a
representative once and for all.

\begin{proposition}\label{prop:characters}
If $p\nmid\#G$, evaluation at the chosen characters gives an isomorphism
\[
 \Zp[G]\longrightarrow\prod_{\chi\in\widehat G/{\sim}}\Zp[\chi],
 \qquad \sum_g a_g g\longmapsto
 \left(\sum_g a_g\chi(g)\right)_\chi .
\]
\end{proposition}
\begin{proof}
An element in the kernel vanishes under every character, since it
vanishes under every conjugate of a representative. Injectivity follows
from character orthogonality. To see surjectivity, let $\mathcal O$
be the ring of integers of a finite unramified extension of $\Qp$
containing the values of all the characters. The idempotents
\[
 e_\chi=\frac{1}{\#G}\sum_{g\in G}\chi(g^{-1})g,\qquad
 E_\chi=\sum_{\rho\sim\chi} e_\rho
\]
belong to $\mathcal O[G]$ and $\Zp[G]$, respectively. The image of
$E_\chi$ is $1$ in the factor indexed by $\chi$ and $0$ in the other
factors. Since the evaluation onto each individual factor is
surjective, multiplying lifts by the corresponding $E_\chi$ and
adding them gives the assertion.
\end{proof}

\begin{corollary}\label{cor:decomp}
Write $G=P\times\Delta$, where $P$ is the Sylow $p$-subgroup and
$\Delta$ is the prime-to-$p$ part of $G$. Then
\[
 \Zp[G]\simeq\prod_{\chi\in\widehat\Delta/{\sim}}\Zp[\chi][P].
\]
\end{corollary}
\begin{proof}
Apply Proposition~\ref{prop:characters} to $\Zp[\Delta]$ in
$\Zp[G]=\Zp[\Delta][P]$.
\end{proof}

For a $\Zp[G]$-module $M$ we set
\[
 M_\chi=M\otimes_{\Zp[G]}\Zp[\chi][P],\qquad
 M\simeq\prod_{\chi\in\widehat\Delta/{\sim}}M_\chi .
\]
We call $M_\chi$ the $\chi$-component of $M$. For an ideal $I$ of
$\Zp[G]$, the notation $I(\chi)$ will mean its image in $\Zp[\chi][P]$.
Each factor is local. Specializing further at a character $\rho$ of $P$
gives a homomorphism to $\Zp[\chi\rho]$. We will distinguish these two
operations when we consider the Teichm\"uller component.

\subsection{Fitting ideals}\label{sec:fitting}
For the definition and elementary properties of Fitting ideals used
here and in \sref{sec:basic}, we refer to Northcott \cite[Chap.~3]{N}.
Let $R$ be a commutative ring and $M$ a finitely generated $R$-module.
Choose a presentation
\[
 R^{(I)}\xrightarrow{\ \varphi\ }R^d\longrightarrow M\longrightarrow 0
\]
and write $A_\varphi$ for the matrix of $\varphi$, with one row for
each relation and one column for each generator.

\begin{definition}\label{def:fitting}
For $r\geq 0$ the $r$-th Fitting ideal $\Fitt_R^r(M)$ is generated
by the minors of order $d-r$ of $A_\varphi$. The ideal is $R$ if
$r\geq d$, and is zero if $d-r>0$ and there are too few rows.
\end{definition}

These ideals are independent of the chosen presentation and form
an increasing filtration
\[
 \Fitt_R^0(M)\subseteq\Fitt_R^1(M)\subseteq\cdots
       \subseteq\Fitt_R^d(M)=R.
\]
Moreover, $\Fitt_R^0(M)\subseteq\Ann_R(M)$.

\begin{example}
Let $R$ be a principal ideal domain and let $M$ be torsion.
Write $M\simeq\bigoplus_{i=1}^d R/(a_i)$ with
$a_1\mid a_2\mid\cdots\mid a_d$ and all $a_i\ne0$.
The diagonal presentation gives
\[
       \Fitt_R^r(M)=(a_1\cdots a_{d-r})\qquad(0\leq r<d).
\]
Thus we can recover the elementary data of the invariant factors from
the filtration. For a product of principal ideal domains the same
observation applies one factor at a time.
\end{example}

\begin{lemma}\label{lem:cyclic}
If $M$ is cyclic, then $\Fitt_R^0(M)=\Ann_R(M)$.
\end{lemma}

\subsection{Tate twists and duals}\label{sec:twists}
Let $\kappa:G_F\to\Zp^\times$ be the cyclotomic character of the
absolute Galois group of $F$. Thus $g\zeta=\zeta^{\kappa(g)}$ for
$\zeta\in\mu_{p^\infty}$. Since $p$ is odd we can write
\[
  \kappa=\omega\langle\kappa\rangle,\qquad
  \omega:G_F\longrightarrow\mu_{p-1},\qquad
  \langle\kappa\rangle:G_F\longrightarrow 1+p\Zp .
\]
We refer to $\omega$ as the Teichm\"uller character. For $a\in\Z$,
$\Zp(a)$ is free of rank one over $\Zp$, with action given by $\kappa^a$.
In particular $\Zp(1)=\varprojlim_m\mu_{p^m}$. Put
$M(a)=M\otimes_{\Zp}\Zp(a)$, with the diagonal action.

Write $\Kc=K_\infty=KF_\infty$, where $F_\infty/F$ is cyclotomic, and
put $\GG_K=\Gal(\Kc/F)$ and $\Lambda_K=\Zp[[\GG_K]]$.
When $\mu_p\subseteq K$, we have $\Kc=K(\mu_{p^\infty})$. In this
case $\kappa$ factors through $\GG_K$, and $\omega$ factors through
$\Delta$. For $a\in\Z$, let $t_a$ denote the continuous automorphism
of $\Lambda_K$ given by
\[
                         t_a(g)=\kappa(g)^a g .
\]
A presentation matrix for $M(a)$ is obtained by applying $t_{-a}$
to a presentation matrix for $M$. Indeed, the coefficient $t_{-a}(g)$
on a twisted generator acts as $g$ did on the original generator.

When $\mu_p\not\subseteq K$, the twisted modules in the tower are
formed over $\widetilde K=K(\mu_p)$ and then descended. More precisely,
we take coinvariants under $\Gal(\widetilde K_\infty/\Kc)$, or under
$\Gal(\widetilde K/K)$ after passing to the finite layer. These groups
are canonically isomorphic, of order prime to $p$. Accordingly, a
statement about the $\omega^n$-component is made over $\widetilde K$
first. It contributes a component over $K$ only if $\omega^n$ descends.

For finite modules we use the Pontryagin dual
$M^\vee=\Hom_{\Zp}(M,\Qp/\Zp)$ with the covariant action
$(g f)(x)=f(gx)$. For a $\Zp$-linear dual the action will be specified
where it occurs. In particular, the star on the classical Iwasawa
module in \sref{sec:iw} denotes the contragredient action.

\subsection{Equivariant \texorpdfstring{$L$}{L}-functions}\label{sec:Lvalues}
Let $S_\infty$, $S_p$ and $S_{\rm ram}$ be the sets of archimedean,
$p$-adic and ramified places of $F$, respectively. Assume
$S\supseteq S_\infty\cup S_{\rm ram}$. For $v\notin S$ let $\sigma_v$
be arithmetic Frobenius and $\Nm v$ the absolute norm. With complex
characters and the corresponding idempotents we put
\[
 \Theta_{S,K/F}(s)
   =\sum_{\chi\in\widehat G}L_{S,K/F}(\chi^{-1},s)e_\chi
   =\prod_{v\notin S}(1-\sigma_v^{-1}(\Nm v)^{-s})^{-1}
                  \qquad(\Re(s)>1).
\]
We use meromorphic continuation elsewhere. By inflation of characters,
restriction to an intermediate field $K'$ carries
$\Theta_{S,K/F}(s)$ to $\Theta_{S,K'/F}(s)$. For a finite set $T$
disjoint from $S$, put
\[
 \delta_{T,K/F}(s)=\prod_{v\in T}(1-\sigma_v^{-1}(\Nm v)^{1-s}),
 \qquad
 \Theta_{S,T,K/F}(s)=\delta_{T,K/F}(s)\Theta_{S,K/F}(s).
\]
We write $\delta_{v,K/F}$ if $T=\{v\}$. The sets $T$ used below are
nonempty and disjoint from $S\cup S_p$. We call them admissible.

\begin{theorem}[Siegel, Deligne--Ribet and Cassou-Nogu\`es]\label{thm:integral}
For $m\geq1$ and $T$ admissible we have
\[
 \Theta_{S,K/F}(1-m)\in\Q[G],\qquad
 \Theta_{S,T,K/F}(1-m)\in\Zp[G].
\]
\end{theorem}
The first assertion is the rationality theorem of Siegel \cite{Si}.
For the second see \cite{DR,CN} and \cite[\S5]{GP}.

\subsection{Quillen \texorpdfstring{$K$}{K}-groups and \'etale cohomology}
For the ring of integers of $K$ we have
$K_0(\mathcal O_K)\simeq\Z\oplus\Cl(\mathcal O_K)$ and
$K_1(\mathcal O_K)\simeq\mathcal O_K^\times$. For $n\geq2$ the groups
$K_{2n-2}(\mathcal O_K)$ are finite and $K_{2n-1}(\mathcal O_K)$
are finitely generated of rank $r_1+r_2$ for $n$ odd and $r_2$ for
$n$ even, where $(r_1,r_2)$ is the signature of $K$. We refer to
\cite{Ko} for the background. The Quillen--Lichtenbaum isomorphisms
for odd $p$ give, for $i=1,2$,
\[
 K_{2n-i}(\OKS)\otimes\Zp \simeq H^i_{\et}(\OKS[1/p],\Zp(n)).
\]
See also \cite[Corollary~6.19]{GP}. Write
$E_{K,n}=H^2_{\et}(\OKS[1/p],\Zp(n))$, so that $A_{K,n}=e_nE_{K,n}$.
Both $W_n(K)$ and $E_{K,n}$ are finite.

\begin{lemma}[Coates--Tate]\label{lem:ann}
We have $W_n(K)\simeq\bigl((\Qp/\Zp)(n)\bigr)^{G_K}$ and
\[
\begin{aligned}
 C_K=\Ann_{\Zp[G]}(W_n(K))
     &=\langle\delta_{T,K/F}(1-n)\mid T\text{ admissible}\rangle\\
     &=\langle\delta_{v,K/F}(1-n)\mid v\notin S\cup S_p\rangle .
\end{aligned}
\]
\end{lemma}
\begin{proof}
For the first two assertions see \cite[Lemma~6.9]{GP}. The last follows
from the product formula for $\delta_{T,K/F}$ and the fact that
singletons are allowed.
\end{proof}

We call $C_K$ the Coates--Tate ideal. In particular $W_n(K)$ is cyclic
as an abelian group, and complex conjugation acts on it by $(-1)^n$.
If $\mu_p\subseteq K$, a choice of a topological generator $\gamma$
of $\Gm$ gives
\[
 W_n(K)\simeq\Zp(n)_{\Gm}
   \simeq\Zp/(\kappa(\gamma)^n-1)\Zp
\]
as $\Zp$-modules, with $G$ acting via the twist. In fact, the connecting
map for $\Zp(n)\subset\Qp(n)$ identifies the invariants of the quotient
with the first cohomology of $\Gm$ on $\Zp(n)$, as $\gamma-1$ acts
invertibly on $\Qp(n)$. Evaluation on $\gamma$ gives the displayed
coinvariants.

\section{Equivariant Iwasawa theory}\label{sec:iw}
\subsection{The equivariant main conjecture of Greither and Popescu}
\label{sec:emc}

We recall the results on Tate modules of $1$-motives that we will use.
For the time being we assume $\mu_p\subseteq K$ and $\mu_K=0$, where
$\mu_K$ denotes the cyclotomic Iwasawa $\mu$-invariant. We enlarge $S$,
if necessary, to include $S_p$. This does not change the cohomology
groups under consideration or the admissible sets $T$. For the special
values at $1-n$ the extra Euler factors at unramified primes above $p$
are units in $\Zp[G]$, since $n\geq2$.

We use the same letters $S,T$ for the sets of primes above them in the
various extensions. Let $K_m$ be the $m$-th layer of $\Kc/K$, so
$[K_m:K]=p^m$, and put $G_m=\Gal(K_m/F)$. We have
\[
       \Lambda_K=\Zp[[\GG_K]]=\varprojlim_m\Zp[G_m].
\]
Let $\mathcal A_{\Kc,T}$ be the direct limit, under extension of
ideals, of the $p$-primary parts of the ray class groups of $K_m$
with modulus supported on the primes above $T$, each with multiplicity
one. In the construction of Greither and Popescu, the divisor group
supported on the finite primes in $S\setminus S_p$ maps to this ray
class group by the divisor class map. This gives the abstract
$1$-motive $\cM^{\Kc}_{S,T}$. Write
\[
 V_T=T_p(\cM^{\Kc}_{S,T})^-,\qquad
 \Lambda_K^-=\tfrac12(1-j)\Lambda_K .
\]
For clarity, the exact sequence defining the two parts of its minus
Tate module is
\[
 0\longrightarrow T_p(\mathcal A_{\Kc,T})^-
 \longrightarrow V_T
 \longrightarrow
    \biggl(\bigoplus_{\substack{w\mid S\\w\nmid p,\ w\ {\rm finite}}}
                   \Zp\,w\biggr)^-
 \longrightarrow 0 .
\]
We refer to \cite[\S\S2--4]{GP} for the construction. In particular,
$V_T$ is free of finite rank over $\Zp$.

\begin{theorem}[Greither--Popescu]\label{thm:pd}
If $V_T\ne0$, then
\[
     \pd_{\Lambda_K}(V_T)=\pd_{\Lambda_K^-}(V_T)=1 .
\]
\end{theorem}
This is \cite[Theorem~4.6]{GP}. In the abelian case one can describe
the zeroth Fitting ideal by means of the equivariant $p$-adic
$L$-function, as follows.

For $m\geq0$ and $a\geq1$, Theorem~\ref{thm:integral} gives elements
$\Theta_{S,T,K_m/F}(1-a)\in\Zp[G_m]$. These elements are compatible
under restriction. Put
\[
 \Theta_{S,T,\Kc/F}(1-a)=
       \bigl(\Theta_{S,T,K_m/F}(1-a)\bigr)_m\in\Lambda_K.
\]
We use a similar notation for $\delta_{T,\Kc/F}(1-a)$. The element
at $a=1$ determines the other values. More precisely, the interpolation
identities in \cite[\S5]{GP} give
\begin{equation}\label{eq:twist}
\begin{aligned}
 \delta_{T,\Kc/F}(1-a)&=t_{1-a}\bigl(\delta_{T,\Kc/F}(0)\bigr),\\
 \Theta_{S,T,\Kc/F}(1-a)&=t_{1-a}\bigl(\Theta_{S,T,\Kc/F}(0)\bigr).
\end{aligned}
\end{equation}
For the first formula one uses $\kappa(\sigma_v)=\Nm v$, where
$\sigma_v$ now denotes the Frobenius in $\GG_K$.

\begin{theorem}[Equivariant main conjecture, Greither--Popescu]\label{thm:emc}
For every admissible $T$ we have
\[
 \Fitt_{\Lambda_K^-}^0(V_T)
       =\bigl(\Theta_{S,T,\Kc/F}(0)\bigr)
\]
as ideals of $\Lambda_K^-$.
\end{theorem}
See \cite[Theorem~5.6]{GP}. In applying this result, we will also
need the Tate module of the local term
\[
 \Delta_{\Kc,T}=\bigoplus_{w\mid T}\kappa(w)^\times ,
\]
where $\kappa(w)$ is the residue field of $\Kc$ at $w$. By
\cite[Lemma~5.22]{GP},
\[
 T_p(\Delta_{\Kc,T})\simeq
     \bigoplus_{v\in T}\Lambda_K/(\delta_{v,\Kc/F}(0)).
\]
In this sum $v$ runs through the primes of $F$ in $T$. In particular
the module on the left is cyclic when $T$ consists of a single prime.

Let $\XS$ be the Galois group over $\Kc$ of the maximal abelian
pro-$p$ extension of $\Kc$ unramified away from $S$. We put
\[
 \mathcal Y=(\XS^+(-n))^*,\qquad D_T=T_p(\Delta_{\Kc,T})^-(n-1),
\]
\[
 Q_{T,n}=(D_T)_{\Gm},\qquad P_{T,n}=(V_T(n-1))_{\Gm}.
\]
Here $M^*=\Hom_{\Zp}(M,\Zp)$ is endowed with the action
$(gf)(x)=f(g^{-1}x)$. We recall the following two exact sequences.

\begin{proposition}\label{prop:towerseq}
There is an exact sequence of $\Lambda_K$-modules
\begin{equation}\label{eq:tower}
 0\longrightarrow\Zp(n)\longrightarrow D_T
   \longrightarrow V_T(n-1)\longrightarrow\mathcal Y\longrightarrow0 .
\end{equation}
\end{proposition}
\begin{proof}
Twist the exact sequence of \cite[Lemma~3.9 and (15)]{GP} by $n-1$.
The initial map comes from the diagonal image of roots of unity in the
residue fields at $T$. The last term is identified with $\mathcal Y$
as in \cite[(39)]{GP}.
\end{proof}

\begin{proposition}\label{prop:finite}
Passage to $\Gm$-coinvariants in \eqref{eq:tower} gives an exact sequence
of finite $R=\Zp[G]$-modules
\begin{equation}\label{eq:finite}
 0\longrightarrow W_n(K)\longrightarrow Q_{T,n}\longrightarrow P_{T,n}
          \longrightarrow A_{K,n}\longrightarrow0.
\end{equation}
Both middle terms have projective dimension at most one. Moreover,
writing $R_n=e_nR$, we have
\begin{equation}\label{eq:middle}
 Q_{T,n}\simeq\bigoplus_{v\in T}R_n/\delta_{v,K/F}(1-n)R_n,\qquad
 \Fitt_{R_n}^0(P_{T,n})=\bigl(\Theta_{S,T,K/F}(1-n)\bigr).
\end{equation}
\end{proposition}
\begin{proof}
The end terms of the sequence of coinvariants are identified in
\cite[Proposition~6.17]{GP}. The description of $Q_{T,n}$ follows from the
local calculation above, twisting and taking coinvariants. Each
$\delta_{v,K/F}(1-n)$ is a non-zero-divisor. Indeed, if $\sigma_v$
has order $f$, multiplying $1-(\Nm v)^n\sigma_v^{-1}$ by the corresponding
geometric sum gives $1-(\Nm v)^{nf}\ne0$. Hence $Q_{T,n}$ is finite, and
right exactness shows that $P_{T,n}$ is finite as well.

For a finite free $\Zp$-module with continuous $\Gm$-action, finiteness
of the coinvariants implies that the invariants vanish. This follows
by considering $\gamma-1$ over $\Qp$. Apply this observation to the
last term of \eqref{eq:tower} and to the image of $D_T$, which is a
submodule of $V_T(n-1)$ and has finite coinvariants as a quotient
of $D_T$. Splitting \eqref{eq:tower} at this image now gives exactness
in \eqref{eq:finite}.

The vanishing of invariants also shows that the length-one projective
resolutions of the middle terms remain exact on taking coinvariants.
Finally apply $t_{1-n}$ and the projection to $R_n$ to the Fitting
ideal in Theorem~\ref{thm:emc}. The result follows from
\eqref{eq:twist} and base change. See \cite[(39)--(41)]{GP}.
\end{proof}

\subsection{Kolyvagin derivatives and the higher equivariant main conjecture}
\label{sec:analytic3}

We recall the higher equivariant main conjecture for the Tate
module $V_T$ proposed by Popescu, Snellman and Stone in their
unpublished manuscript \cite{PSS}. We state it on the minus
component, using the following notation for Kolyvagin derivatives.

Suppose that $\mu_p\subseteq K$ and that the cyclotomic $\mu$-invariant
of $K$ vanishes. We take $S$ to contain the archimedean places, the
places above $p$ and those ramified in $K/F$. Fix a nonempty finite
set $T$ of finite places of $F$ outside $S$. For $N,s\geq 1$, let
$\mathcal L_{N,s,T}$ consist of the composita $L=KL_0$ for which
$L_0/F$ is totally real and abelian, unramified at $T$, and
\[
 L_0\cap\mathcal K=F,\qquad
 D_L:=\Gal(L_0/F)\simeq(\Z/p^{2N}\Z)^s.
\]
Write $\mathcal L=L_\infty=\mathcal K L_0$,
$\mathcal G_L=\Gal(\mathcal L/F)$ and $\Lambda_L=\Zp[[\mathcal G_L]]$.
In passing to $L$ we enlarge $S$ to
$S_L=S\cup S_{\mathrm{ram}}(L/F)$. In particular the Euler factors at
the newly ramified primes are omitted.

Choose generators $\sigma_1,\ldots,\sigma_s$ of the cyclic factors of
$D_L$ and put $X_j=\sigma_j-1$. The disjointness assumption gives
\[
 \Lambda_L\simeq\Lambda_K[D_L]\simeq
 \frac{\Lambda_K[X_1,\ldots,X_s]}
      {\bigl((1+X_j)^{p^{2N}}-1\mid 1\leq j\leq s\bigr)}.
\]
For the Kolyvagin derivatives we use the coefficient construction
of Kurihara \cite[\S8, p.~70]{Ku}. For $I=(i_1,\ldots,i_s)\in\Z_{\geq0}^s$, set $|I|=\sum_j i_j$ and
$X^I=\prod_j X_j^{i_j}$. For $\xi\in\Lambda_L$ and $|I|\leq p^N$, we
define the Kolyvagin derivative $\partial_I(\xi)\in\Lambda_K/p^N\Lambda_K$
to be the coefficient of $X^I$ in any polynomial representative of
$\xi$, reduced modulo $p^N$. Indeed, for $1\leq a\leq p^N$ one has
\[
 v_p\binom{p^{2N}}{a}
 =2N-v_p(a)+v_p\binom{p^{2N}-1}{a-1}\geq N .
\]
Consequently all coefficients of degree at most $p^N$ in the defining
relations and their polynomial multiples vanish modulo $p^N$. In
particular, for $\xi,\eta\in\Lambda_L$,
\begin{equation}\label{eq:analytic-product}
 \partial_I(\xi\eta)
   =\sum_{J+J'=I}\partial_J(\xi)\partial_{J'}(\eta)
   \qquad (|I|\leq p^N).
\end{equation}
A change of cyclic generators replaces each $X_j$ by a polynomial
with zero constant term. Thus the ideal generated by all the
coefficients of degree at most $r\leq p^N$ is unchanged, by applying
the substitution in both directions. For $K$ itself we write
$\partial_{\varnothing}$ for reduction modulo $p^N$.

Put $V_T=T_p(\mathcal M_{S,T}^{\mathcal K})^-$ and write
$\Lambda_{K,N}^{(n)}=e_n\Lambda_K/p^Ne_n\Lambda_K$.
In particular $\Lambda_{K,N}^{(1)}$ is the minus component.
For $n\geq 1$ and $0\leq r\leq p^N$ let $\mathfrak D_{r,N}(T,n)$
be the ideal of $\Lambda_{K,N}^{(n)}$ generated by
\begin{align*}
 &\partial_{\varnothing}\bigl(\Theta_{S,T,\mathcal K/F}(1-n)\bigr),\\
 &\partial_I\bigl(\Theta_{S_L,T,\mathcal L/F}(1-n)\bigr)
     \qquad\bigl(s\geq1,\ L\in\mathcal L_{N,s,T},\ |I|\leq r\bigr).
\end{align*}
Here the value at $1-n$ denotes the image under $t_{1-n}$ of the
element at zero. We keep the base value separate from the constant
coefficient obtained over an auxiliary field.

\begin{conjecture}[Popescu--Snellman--Stone {\cite{PSS}}]\label{cf:untwisted}
Let $r\geq0$. For every $N\geq1$ such that $p^N\geq r$, we have
an equality of ideals of $\Lambda_{K,N}^{(1)}$
\[
 \Fitt^r_{\Lambda_{K,N}^{(1)}}(V_T/p^N V_T)
       =\mathfrak D_{r,N}(T,1).
\]
\end{conjecture}

For our purposes, we shall need a twisted version of the above
conjecture.

\begin{proposition}\label{prop:analytic-twist}
Assume that Conjecture~\ref{cf:untwisted} holds for the given $T$,
$r$ and $N$. Then, for every $n\geq2$, we have
\[
 \Fitt^r_{\Lambda_{K,N}^{(n)}}\bigl(V_T(n-1)/p^N V_T(n-1)\bigr)
       =\mathfrak D_{r,N}(T,n).
\]
\end{proposition}
\begin{proof}
Apply $t_{1-n}$ to both sides of the equality in
Conjecture~\ref{cf:untwisted}.
The twist by $n-1$ changes the action of $g$ to that of
$\kappa(g)^{n-1}g$. Applying $t_{1-n}$ to the entries of a presentation
matrix thus gives a presentation on the corresponding twisted
generators. This carries the ideals of minors to the required ideals,
since $t_{1-n}(e_1)=e_n$. On the other hand, $D_L$ fixes $\mathcal K$
and hence every $p$-power root of unity. Thus $t_{1-n}$ fixes the
variables $X_j$ and acts on their coefficients by the twist on
$\Lambda_K$. It commutes with each $\partial_I$ and with
$\partial_{\varnothing}$, as desired.
\end{proof}

At $r=0$ the base value gives the equivariant main conjecture of
Greither and Popescu~\cite{GP}. The auxiliary constant coefficients
are multiples of this value by the Euler factors at $S_L\setminus S$,
as follows by restriction to $\mathcal K$.

\section{The higher Coates--Sinnott conjectures}\label{sec:hcs}

\subsection{The original conjecture and its refinement}
We return to the notation of \sref{sec:prelim}. Let $R=\Zp[G]$,
where $G=\Gal(K/F)$, $K$ is CM and $F$ is totally real. In the
formulation of the Coates--Sinnott conjecture in terms of \'etale
cohomology one considers the following inclusion, for $n\geq2$,
\[
 \Ann_R(W_n(K))\,\Theta_{S,K/F}(1-n)\subseteq\Ann_R(E_{K,n}).
\]
See \cite{CS,Po} for the original conjecture and its cohomological
formulation. Recall that $W_n(K)$ denotes only the torsion subgroup.
For later use put
\[
 e_n=e_n(K/F)=
 \begin{cases}
 (1+j)/2,&n\text{ even},\\
 (1-j)/2,&n\text{ odd}.
 \end{cases}
\]

\begin{theorem}[Greither--Popescu {\cite[Theorem~6.11]{GP}}]\label{thm:cs}
Suppose that $p$ is odd and that the cyclotomic $\mu$-invariant of
$\widetilde K=K(\mu_p)$ vanishes. Then
\[
       C_K\,\Theta_{S,K/F}(1-n)=e_n\Fitt_R^0(E_{K,n}).
\]
\end{theorem}
Since $\Fitt_R^0(E_{K,n})$ annihilates $E_{K,n}$, this equality implies
the above inclusion. We shall work under the hypotheses of
Theorem~\ref{thm:cs} through \sref{sec:teich}.

\subsection{The algebraic higher Coates--Sinnott conjecture}
We recall the conjecture formulated in \cite[Conjecture~4.2]{Y}.
We shall prove it in Theorem~\ref{thm:full}.

\begin{conjecture}[Algebraic higher Coates--Sinnott conjecture]\label{conj:module}
With the notation and hypotheses of Theorem~\ref{thm:cs}, we have
\begin{equation}\label{eq:conjecture}
 \Fitt_R^r(A_{K,n})=
 \sum_T\Fitt_R^r\left(
       \bigl(T_p(\cM_{S,T}^{\Kc})^-(n-1)\bigr)_{\Gm}\right)
       \qquad(r\geq1),
\end{equation}
where $T$ runs through the finite nonempty sets of finite places
of $F$ disjoint from $S\cup S_p$.
\end{conjecture}

We would like to explain in what sense \eqref{eq:conjecture}
generalizes Theorem~\ref{thm:cs}. Projecting to $R_n=e_nR$ and using
Lemma~\ref{lem:ann} and \eqref{eq:middle}, we obtain
\begin{equation}\label{eq:zero}
\begin{aligned}
 \Fitt_{R_n}^0(A_{K,n})
    &=C_K\,\Theta_{S,K/F}(1-n)\\
    &=\sum_T R_n\,\delta_{T,K/F}(1-n)\Theta_{S,K/F}(1-n)\\
    &=\sum_T R_n\,\Theta_{S,T,K/F}(1-n)
      =\sum_T\Fitt_{R_n}^0(P_{T,n}).
\end{aligned}
\end{equation}
For $\mu_p\not\subseteq K$ the same calculation follows by descent
as in Lemma~\ref{lem:descent} below. Both $A_{K,n}$ and the $P_{T,n}$
vanish on $(1-e_n)R$. Their Fitting ideals there are the unit ideal
at every index. Thus \eqref{eq:zero} is equivalent to the case $r=0$
of \eqref{eq:conjecture} over $R$.

The right hand side of \eqref{eq:conjecture} still involves Tate
modules. To express it in terms of special values one would need a
description of their higher Fitting ideals. This is the reason for
introducing the coefficients of \sref{sec:analytic3}.

\subsection{The analytic higher Coates--Sinnott conjecture}
\label{sec:analytic4}

We return to the notation of \S\ref{sec:analytic3}, with $n\geq2$,
$\mu_p\subseteq K$ and $1\leq r\leq p^N$. Let $I_{\mathcal G_L}$
be the closed augmentation ideal of $\Lambda_L$. We write
$\Theta_{S_L,\mathcal L/F}(1-n)$ for the unsmoothed equivariant
$L$-element in the total ring of fractions. Put
\[
 \operatorname{Stick}^{0}(L/F,S,n)_\infty
  =t_{-n}(I_{\mathcal G_L})\,\Theta_{S_L,\mathcal L/F}(1-n).
\]
For a finite place $v\notin S_L$, denote its arithmetic Frobenius
in $\mathcal G_L$ by $\sigma_v$. As $\kappa(\sigma_v)=\mathrm Nv$,
the smoothing factor at $v$ satisfies
\[
 \delta_{v,\mathcal L}(1-n)
 =1-(\mathrm Nv)^n\sigma_v^{-1}
 =(\mathrm Nv)^n\sigma_v^{-1}t_{-n}(\sigma_v-1).
\]
By Chebotarev the $\sigma_v$ are dense in $\mathcal G_L$.
Consequently the $\delta_{v,\mathcal L}(1-n)$ generate
$t_{-n}(I_{\mathcal G_L})$. In fact $\Lambda_L$ is compact and
Noetherian, so each ideal is closed, being the image of a finite
product of copies of $\Lambda_L$. By the integrality of the smoothed
values (see \cite[\S5]{GP}) we obtain
\begin{equation}\label{eq:stick-generated}
 \operatorname{Stick}^{0}(L/F,S,n)_\infty
 =\big\langle\Theta_{S_L,\{v\},\mathcal L/F}(1-n)
                  \mid v\notin S_L\big\rangle_{\Lambda_L}
 \subseteq e_n\Lambda_L.
\end{equation}

Let $\operatorname{Stick}^r(K/F,S,n,N)_\infty$ be the ideal of
$\Lambda_{K,N}^{(n)}$ generated by all $\partial_I(\xi)$ with
\[
 \xi\in\operatorname{Stick}^{0}(L/F,S,n)_\infty,\qquad
 L\in\mathcal L_{N,s,T},\qquad s\geq1,\qquad |I|\leq r,
\]
as $T$ varies over all admissible sets. Let
$\rho_N:\Lambda_{K,N}^{(n)}\to R_{n,N}:=e_n\Zp[G]/p^Ne_n\Zp[G]$
be the natural projection. We denote the image of this ideal by
$\operatorname{Stick}^r(K/F,S,n,N)$ and put
$A_{n,N}=A_{K,n}/p^NA_{K,n}$.

We can now state the analytic formulation proposed in
\cite[Conjecture~4.3]{Y}.

\begin{conjecture}[Analytic higher Coates--Sinnott conjecture]\label{cf:finite}
Assume that $\mu_p\subseteq K$ and let $r\geq1$. For all sufficiently
large $N$ with $p^N\geq\max\{r,\#E_{K,n}\}$, we have
\[
 \Fitt^r_{R_{n,N}}(A_{n,N})
       =\operatorname{Stick}^r(K/F,S,n,N).
\]
\end{conjecture}

\smallskip
\noindent\emph{Remark.} Chen \cite[Theorems~5.1, 5.6 and 5.7]{C}
gave another proof of Conjecture~\ref{conj:module} and counterexamples
to Conjectures~\ref{cf:untwisted} and~\ref{cf:finite} in the generality
stated above.

We now explain the relation between the two formulations of the
higher Coates--Sinnott conjecture. The following implication is
the one proved in \cite[Proposition~4.1]{Y}.

\begin{proposition}\label{prop:analytic-comparison}
Assume that Conjecture~\ref{cf:untwisted} holds for every admissible
$T$ and that Conjecture~\ref{conj:module} holds. Then
Conjecture~\ref{cf:finite} holds.
\end{proposition}
\begin{proof}
Fix $r$ and $N$ as in Conjecture~\ref{cf:finite}. Put $D=R_{n,N}$ and
$J=\operatorname{Stick}^r(K/F,S,n,N)$. By Conjecture~\ref{conj:module}
and base change for Fitting ideals, it suffices to show that the sum
of the $r$-th Fitting ideals of $P_{T,n}/p^NP_{T,n}$ over $D$ is $J$.
Applying Proposition~\ref{prop:analytic-twist} for each $T$ and
passing to $\Gm$-coinvariants, we obtain
\begin{equation}\label{eq:comparison-sum}
 \Fitt_D^r(A_{n,N})
 =\sum_T\Fitt_D^r(P_{T,n}/p^NP_{T,n})
 =\sum_T\rho_N\bigl(\mathfrak D_{r,N}(T,n)\bigr).
\end{equation}
For $L\in\mathcal L_{N,s,T}$ with $s\geq1$, the product of the
smoothing factors at $T$ belongs to $t_{-n}(I_{\mathcal G_L})$,
since $T$ is nonempty. Thus the images of all the auxiliary
derivatives on the right hand side belong to $J$. The base terms
generate $\Fitt_D^0(A_{n,N})$ by \eqref{eq:zero}. To prove the first inclusion
it therefore suffices to show that $\Fitt_D^0(A_{n,N})\subseteq J$.

Choose $d\geq0$ such that $p^d\Theta_{S,K/F}(1-n)\in\Zp[G]$.
By the Chebotarev density theorem there exists a prime $v\notin S$
splitting completely in $K(\mu_{p^{N+d}})/F$. Then $\sigma_v=1$
in $G$ and $\Nm v\equiv1\pmod{p^{N+d}}$. Hence
\[
 \Theta_{S,\{v\},K/F}(1-n)
 =\bigl(1-(\Nm v)^n\bigr)\Theta_{S,K/F}(1-n)
 \equiv0\pmod{p^N\Zp[G]}.
\]
For $T=\{v\}$ the base term therefore vanishes after applying $\rho_N$.
Writing $\overline P_v=P_{v,n}/p^NP_{v,n}$, we obtain from
Proposition~\ref{prop:analytic-twist} by base change
\[
 \Fitt_D^r(\overline P_v)
 =\rho_N\bigl(\mathfrak D_{r,N}(\{v\},n)\bigr)\subseteq J.
\]

By \eqref{eq:finite} and \eqref{eq:middle}, the kernel of
$\overline P_v\twoheadrightarrow A_{n,N}$ is the image of the cyclic module
$Q_{\{v\},n}/p^NQ_{\{v\},n}$. Take a presentation of $\overline P_v$ on
$a\geq1$ generators and adjoin one row representing a generator of
this kernel. The resulting matrix presents $A_{n,N}$. Expand each minor
of order $a$ along the new row if it occurs, and along any row
otherwise. In either case the cofactors are, up to sign, minors of
order $a-1$ of the original matrix. Since $r\geq1$, we obtain
\[
 \Fitt_D^0(A_{n,N})\subseteq\Fitt_D^1(\overline P_v)
       \subseteq\Fitt_D^r(\overline P_v)\subseteq J.
\]
This proves $\Fitt_D^r(A_{n,N})\subseteq J$ by \eqref{eq:comparison-sum}.

Conversely, by \eqref{eq:stick-generated} any $\xi$ occurring in the
definition of $\operatorname{Stick}^r(K/F,S,n,N)_\infty$ is a finite
sum of terms $c\,\Theta_{S_L,\{w\},\mathcal L/F}(1-n)$ with
$c\in\Lambda_L$ and $w\notin S_L$. We have
$L\in\mathcal L_{N,s,\{w\}}$. By \eqref{eq:analytic-product}, the
coefficient of order $I$ of each term is a linear combination of
$\partial_{I'}(\Theta_{S_L,\{w\},\mathcal L/F}(1-n))$ with
$|I'|\leq |I|\leq r$. These are among the auxiliary generators for
$T=\{w\}$. Applying $\rho_N$ and using \eqref{eq:comparison-sum}
gives $J\subseteq\Fitt_D^r(A_{n,N})$, as desired.
\end{proof}

\section{Fitting ideals of four-term exact sequences}\label{sec:alg}

We first recall some properties of Fitting ideals and the four-term
identity of Burns, Cornacchia and Greither. In \sref{sec:cyclic-four}
we consider the case in which $P$ is cyclic. We can then pass from a
presentation of $P'$ to one of $A'$ by adding a single relation.
This observation leads to the inclusion of
Proposition~\ref{prop:weighted} and to the sum formula of
\sref{sec:sum}.

\subsection{Basic properties}\label{sec:basic}

Let $R$ be a commutative ring. As in \sref{sec:fitting}, the rows
of a presentation matrix are the relations. If $M$ presents $U$ on
$t$ generators and $I_j(M)$ denotes the ideal of minors of order $j$,
then $\Fitt_R^r(U)=I_{t-r}(M)$. We recall without proof the following
elementary properties of Fitting ideals. For these we refer to
Northcott \cite[Chap.~3]{N}.

\begin{lemma}\label{lem:surj}
If $M_1\twoheadrightarrow M_2$ is a surjection of finitely generated
$R$-modules, then, for every $r\geq 0$,
\[
 \Fitt_R^r(M_1)\subseteq\Fitt_R^r(M_2).
\]
\end{lemma}

\begin{lemma}\label{lem:alg-direct}
For finitely generated $R$-modules $M_1$ and $M_3$, we have
\[
 \Fitt_R^r(M_1\oplus M_3)
   =\sum_{\substack{i,j\geq 0\\i+j=r}}
          \Fitt_R^i(M_1)\Fitt_R^j(M_3)
 \qquad (r\geq 0).
\]
\end{lemma}

\begin{lemma}\label{lem:base}
If $R'$ is a commutative $R$-algebra and $M$ is a finitely generated
$R$-module, then
\[
 \Fitt_{R'}^r(M\otimes_R R')=\Fitt_R^r(M)R'
 \qquad (r\geq 0).
\]
\end{lemma}

\subsection{Cohomological triviality and quadratic presentations}

For the rest of this section, unless otherwise stated, let $G$ be a
finite abelian group, $p$ a prime and $R=\Zp[G]$. We use the word
\emph{finite} to mean finite as a set.

\begin{definition}\label{def:alg-CT}
An $R$-module $M$ is $G$-cohomologically trivial if its Tate
cohomology groups $\widehat H^i(L,M)$ vanish for all subgroups
$L\subseteq G$ and all $i\in\Z$.
\end{definition}

\begin{definition}\label{def:alg-quadratic}
A quadratic presentation of $M$ is an exact sequence
$R^t\xrightarrow{\alpha}R^t\to M\to 0$. We call the presentation
strong if $\alpha$ is injective.
\end{definition}

\begin{proposition}[Nakayama--Serre]\label{prop:CT}
For a finite $R$-module $M$ the following conditions are equivalent.
\begin{enumerate}
 \item $M$ is $G$-cohomologically trivial.
 \item $\pd_R(M)\leq 1$.
 \item $M$ admits a strong quadratic presentation.
\end{enumerate}
\end{proposition}
\begin{proof}
Choose an exact sequence $0\to L\to R^t\to M\to 0$. The long exact
sequence of Tate cohomology for each subgroup of $G$ shows that
$M$ is cohomologically trivial if and only if $L$ is. Since $L$
is free over $\Zp$, the projectivity criterion of
\cite[Chap.~IX]{Se}, applied over $\Zp$, identifies
this condition with the projectivity of $L$ over $R$. This proves
the equivalence of the first two conditions.

If $L$ is projective, it is free on each local factor of $R$. Since
$M$ is finite, inverting $p$ identifies $L[1/p]$ with $R[1/p]^t$.
Thus the rank on every local factor is $t$, and $L\simeq R^t$. This
gives (3), which in turn implies (2).
\end{proof}

\begin{corollary}\label{cor:alg-regular}
If $M$ satisfies the conditions of Proposition~\ref{prop:CT}, then
$\Fitt_R^0(M)$ is principal with a non-zero-divisor as generator.
\end{corollary}
\begin{proof}
The determinant of the square relation matrix generates $\Fitt_R^0(M)$
and is a unit in $R[1/p]$. The assertion follows since $R$ is
$\Zp$-free.
\end{proof}

\begin{lemma}[{\cite[Chap.~3]{N}}]\label{lem:alg-mult}
Let $0\to A\to M\to C\to 0$ be an exact sequence of finitely generated
$R$-modules. If $C$ admits a strong quadratic presentation, then
\[
 \Fitt_R^0(M)=\Fitt_R^0(A)\Fitt_R^0(C).
\]
\end{lemma}

\subsection{A technical result of Burns, Cornacchia and Greither}

We recall the four-term identity of Cornacchia and Greither
\cite{CG}, with the correction of Burns and Greither
\cite[Lemma~5]{BG}. See also \cite[Proposition~7.3]{GP}.
We give the details of the proof, since the way in which the dual
enters the formula will be important below. For a finite $R$-module $U$
we endow $U^\vee=\Hom_{\Zp}(U,\Qp/\Zp)$ with the covariant action
$(a\varphi)(u)=\varphi(au)$ for $a\in R$.

\begin{proposition}[Burns--Cornacchia--Greither]\label{prop:BCG}
Suppose that we have an exact sequence of finite $R$-modules
\begin{equation}\label{eq:alg-four}
  0\longrightarrow A\longrightarrow P\longrightarrow P'
    \longrightarrow A'\longrightarrow 0
\end{equation}
with $\pd_R(P)\leq 1$ and $\pd_R(P')\leq 1$. Then
\[
  \Fitt_R^0(A')\Fitt_R^0(P)
     =\Fitt_R^0(A^\vee)\Fitt_R^0(P').
\]
\end{proposition}

We first establish three auxiliary results.

\begin{lemma}\label{lem:alg-dual}
If $Q$ is finite and $G$-cohomologically trivial, then so is
$Q^\vee$, and $\Fitt_R^r(Q^\vee)=\Fitt_R^r(Q)$ for every $r\geq0$.
\end{lemma}
\begin{proof}
Choose a strong quadratic presentation
$0\to R^t\xrightarrow{\alpha}R^t\to Q\to 0$. Since
$\Hom_{\Zp}(Q,\Zp)=0$ and $R^t$ is $\Zp$-free, dualizing over $\Zp$
gives an exact sequence
\[
 0\longrightarrow\Hom_{\Zp}(R^t,\Zp)
 \xrightarrow{\alpha^*}\Hom_{\Zp}(R^t,\Zp)
 \longrightarrow\Ext^1_{\Zp}(Q,\Zp)\longrightarrow0 .
\]
The sequence $0\to\Zp\to\Qp\to\Qp/\Zp\to0$ identifies the last module
with $Q^\vee$, since $\Hom_{\Zp}(Q,\Qp)=\Ext^1_{\Zp}(Q,\Qp)=0$.
The pairing which sends $a,b\in R$ to the coefficient of $1$ in $ab$
is perfect over $\Zp$. It identifies $\Hom_{\Zp}(R,\Zp)$ with $R$
for the covariant action. Under this identification the matrix
of $\alpha^*$ is the transpose of that of $\alpha$. Thus we obtain
a strong quadratic presentation of $Q^\vee$. Since transposition
preserves the minors of every order up to reindexing, the assertion
follows.
\end{proof}

\begin{lemma}\label{lem:alg-selfdual}
If $f$ is a non-zero-divisor of $R$, then $(R/fR)^\vee\simeq R/fR$
as $R$-modules.
\end{lemma}
\begin{proof}
Multiplication by $f$ on $R$ is injective with finite cokernel, since
$R$ is finite free over $\Zp$. Its one-by-one matrix is its own
transpose, so the preceding proof gives the desired isomorphism.
\end{proof}

\begin{lemma}[Cornacchia--Greither]\label{lem:alg-common}
Let $f$ be as in Lemma~\ref{lem:alg-selfdual} and put $D=R/fR$.
If the sequence
\[
 0\longrightarrow\widetilde A\longrightarrow D^n
 \xrightarrow{\alpha}D^n\longrightarrow\widetilde A'\longrightarrow0
\]
is exact, then
$\Fitt_R^0(\widetilde A^\vee)=\Fitt_R^0(\widetilde A')$.
\end{lemma}
\begin{proof}
Lift the matrix of $\alpha$ to a matrix $U$ over $R$. The rows of
$U$ together with those of $f\,\mathrm{Id}_n$ present $\widetilde A'$.
Using the same isomorphism of Lemma~\ref{lem:alg-selfdual} on each copy
of $D$, the dual map has the transposed matrix. Thus $\widetilde A^\vee$
is presented by the rows of $U^{\mathsf t}$ and $f\,\mathrm{Id}_n$.
Expansion along the rows from $f\,\mathrm{Id}_n$ gives
\[
 \Fitt_R^0(\widetilde A')
   =\sum_{i=0}^n f^i I_{n-i}(U)
   =\sum_{i=0}^n f^i I_{n-i}(U^{\mathsf t})
   =\Fitt_R^0(\widetilde A^\vee).
\]
Every minor of $U$ occurs in the first sum, since we can append the
rows of $f\,\mathrm{Id}_n$ indexed by its complementary columns.
\end{proof}

\begin{proof}[Proof of Proposition~\ref{prop:BCG}]
For brevity, write $F(U)=\Fitt_R^0(U)$. By Corollary~\ref{cor:alg-regular}
we have $F(P)=(\delta)$ and $F(P')=(\delta')$ for non-zero-divisors
$\delta,\delta'$ of $R$. Put $f=\delta\delta'$ and $D=R/fR$.
Since the initial Fitting ideal of a module annihilates it, $f$ kills
both $P$ and $P'$. Let $C$ be the image of $P\to P'$ in
\eqref{eq:alg-four}. Choose $n$ large enough to have surjections
$D^n\twoheadrightarrow P$ and $D^n\twoheadrightarrow (P')^\vee$.

Let $Q$ be the kernel of the first surjection. Dualizing the second
and using Lemma~\ref{lem:alg-selfdual}, we obtain the two exact sequences
\[
 \begin{aligned}
 &0\longrightarrow Q\longrightarrow D^n\longrightarrow P
     \longrightarrow0,\\
 &0\longrightarrow P'\longrightarrow D^n\longrightarrow Q'
     \longrightarrow0,
 \end{aligned}
\]
where $Q'$ denotes the cokernel of the injection just obtained. Both
$Q$ and $Q'$ are cohomologically trivial by the long exact sequences
of Tate cohomology. Lemma~\ref{lem:alg-mult} gives
\begin{equation}\label{eq:alg-products}
 F(Q)F(P)=(f^n)=F(Q')F(P').
\end{equation}

Now let $\widetilde A$ be the kernel of $D^n\to P\to C$, and let
$\widetilde A'$ be the cokernel of $C\to P'\to D^n$. We get
\[
 0\longrightarrow\widetilde A\longrightarrow D^n\longrightarrow
 D^n\longrightarrow\widetilde A'\longrightarrow0
\]
by composing the surjection onto $C$ with the injection of $C$.
On comparing the kernels and cokernels with those in
\eqref{eq:alg-four}, we also get
\[
 \begin{aligned}
 &0\longrightarrow Q\longrightarrow\widetilde A\longrightarrow A
     \longrightarrow0,\\
 &0\longrightarrow A'\longrightarrow\widetilde A'\longrightarrow Q'
     \longrightarrow0.
 \end{aligned}
\]
We dualize the first of these sequences so that its last nonzero
term is $Q^\vee$. This allows us to apply Lemma~\ref{lem:alg-mult} to
both sequences. By Lemmas~\ref{lem:alg-dual} and~\ref{lem:alg-common},
\[
 F(A^\vee)F(Q)=F(A^\vee)F(Q^\vee)
 = F(\widetilde A^\vee)=F(\widetilde A')=F(A')F(Q').
\]
Multiplying both sides by $F(P)F(P')$ and using
\eqref{eq:alg-products}, we obtain
\[
 f^n F(A^\vee)F(P')=f^n F(A')F(P).
\]
Since $f^n$ is a non-zero-divisor, we can cancel it.
\end{proof}

\subsection{Four-term exact sequences with cyclic \texorpdfstring{$P$}{P}}
\label{sec:cyclic-four}

It is natural to ask how much of Proposition~\ref{prop:BCG} carries
over to higher Fitting ideals. When $P$ is cyclic, an inclusion was
proved in \cite[Proposition~5.3]{Y}. We shall prove it in greater
generality, starting with an elementary observation concerning the
initial Fitting ideals.

Let $R$ be a commutative Noetherian ring and suppose that we have
an exact sequence of finitely generated $R$-modules
\[
 0\longrightarrow A\longrightarrow P\longrightarrow P'
   \xrightarrow{f} A'\longrightarrow 0,
 \qquad P=R/(\delta).
\]
In particular, $\Fitt_R^0(P)=(\delta)$. We make no assumption on
$\delta$.

\begin{observation}
Suppose that $\Fitt_R^0(P')=(\Omega)$, where $\Omega$ is a
non-zero-divisor of $R$. Then
\[
 \Fitt_R^0(A')\Fitt_R^0(P)
 \subseteq \Ann_R(A)\Fitt_R^0(P').
\]
\end{observation}
\begin{proof}
Let $C$ be the image of $P\to P'$ and put $J=\Ann_R(C)$. Since
$P$ is cyclic, we have $C\simeq R/J$ and $A\simeq J/(\delta)$.
In particular,
\[
 \Ann_R(A)=((\delta):J)=\{y\in R\mid yJ\subseteq(\delta)\}.
\]
Applying the product inclusion for initial Fitting ideals
\cite[Chap.~3]{N} to the exact sequence
$0\to C\to P'\to A'\to0$, we obtain
\[
 J\Fitt_R^0(A')=\Fitt_R^0(C)\Fitt_R^0(A')
     \subseteq\Fitt_R^0(P')=(\Omega).
\]
Let $x\in\Fitt_R^0(A')$. Since $\delta\in J$, we may write
$\delta x=\Omega y$ with $y\in R$. For any $a\in J$, we may
likewise write $ax=\Omega z$ with $z\in R$. Thus
\[
                 \Omega ay=a\delta x=\delta\Omega z .
\]
Cancelling $\Omega$ gives $ay=\delta z$. It follows that
$y\in((\delta):J)=\Ann_R(A)$ and hence that
$\delta x\in\Ann_R(A)\Fitt_R^0(P')$, as desired.
\end{proof}

We now turn to the higher Fitting ideals. We use the convention
on rows of a presentation matrix introduced in \sref{sec:fitting}.

\begin{proposition}\label{prop:weighted}
With the above notation, assume that $P'$ admits a strong quadratic
presentation. Then, for every $r\geq1$, we have
\[
 \Fitt_R^r(A')\Fitt_R^0(P)
   \subseteq\Ann_R(A)\Fitt_R^r(P').
\]
\end{proposition}

\begin{proof}
Choose a strong quadratic presentation
\[
 0\longrightarrow R^n\xrightarrow{\tau_1}R^n
     \xrightarrow{\varphi_1}P'\longrightarrow0 .
\]
We may take $n\geq1$. Let $M_1$ be the matrix of $\tau_1$. For our
purposes it will be convenient to identify the first copy of $R^n$
with the kernel $K_{\varphi_1}$ of $\varphi_1$ in the second copy.
In particular, $K_{\varphi_1}$ is free of rank $n$ over $R$. Choosing
an $R$-basis of $K_{\varphi_1}$ amounts to choosing the rows
$\vec\alpha^{(i)}=(\alpha_{i1},\ldots,\alpha_{in})$ of
\[
 M_1=\begin{pmatrix}
 \alpha_{11}&\alpha_{12}&\cdots&\alpha_{1n}\\
 \alpha_{21}&\alpha_{22}&\cdots&\alpha_{2n}\\
 \vdots&\vdots&&\vdots\\
 \alpha_{n1}&\alpha_{n2}&\cdots&\alpha_{nn}
 \end{pmatrix}.
\]

Let $p_i=\varphi_1(e_i)$, where $e_i$ is the $i$-th standard basis
vector of $R^n$. Recall that $P$ can be generated by a single
element, say $b$. Denote its image in $P'$ by $\widetilde b$.
Since the $p_i$ generate $P'$, we may write
\begin{equation}\label{eq:alg-beta}
 \widetilde b=\sum_{i=1}^n\beta_i p_i,\qquad
 \vec\beta=(\beta_1,\ldots,\beta_n)\in R^n .
\end{equation}
Put $\varphi_2=f\circ\varphi_1$. Then the elements $f(p_i)$
generate $A'$. The advantage of the above point of view is that
we can now compare the two kernels $K_{\varphi_1}$ and
$K_{\varphi_2}$ inside the same free module. Indeed, we have the
commutative diagram with exact rows
\[
\begin{CD}
0 @>>> K_{\varphi_1} @>>> R^n @>{\varphi_1}>> P' @>>> 0\\
@. @VVV @| @V{f}VV @.\\
0 @>>> K_{\varphi_2} @>>> R^n @>{\varphi_2}>> A' @>>> 0 .
\end{CD}
\]
The snake lemma gives an isomorphism
\[
 K_{\varphi_2}/K_{\varphi_1}\xrightarrow{\ \sim\ }
       \ker f=R\widetilde b
\]
induced by $\varphi_1$. Under this isomorphism the class of
$\vec\beta$ maps to $\widetilde b$, by \eqref{eq:alg-beta}.
More explicitly, for any $\vec u\in K_{\varphi_2}$ we have
$\varphi_1(\vec u)=a\widetilde b$ for some $a\in R$, and hence
$\vec u-a\vec\beta\in K_{\varphi_1}$. It follows that
\[
 K_{\varphi_2}=K_{\varphi_1}+R\vec\beta .
\]
Thus we obtain a presentation
$R^{n+1}\xrightarrow{M_2}R^n\xrightarrow{\varphi_2}A'\to0$
by adjoining the single row $\vec\beta$ to $M_1$, i.e.,
\[
 M_2=\begin{pmatrix}M_1\\ \vec\beta\end{pmatrix}
     =\begin{pmatrix}
       \alpha_{11}&\cdots&\alpha_{1n}\\
       \vdots&&\vdots\\
       \alpha_{n1}&\cdots&\alpha_{nn}\\
       \beta_1&\cdots&\beta_n
       \end{pmatrix}.
\]

Put $\Omega=\det M_1$, so that $\Fitt_R^0(P')=(\Omega)$. Since
$\tau_1$ is injective, $\Omega$ is a non-zero-divisor. Indeed, if
$\Omega$ were a zero-divisor, it would belong to an associated
prime $\mathfrak p=\Ann_R(a)$ of $R$, with $a\ne0$. Over the
fraction field of $R/\mathfrak p$ the reduction of $M_1$ would be
singular. Clearing denominators and lifting to $R$, we would obtain
a row $\vec u\notin\mathfrak p R^n$ with
$\vec u M_1\in\mathfrak p R^n$. Then $a\vec u\ne0$ and
$a\vec u M_1=0$, a contradiction.

We first compute $\Fitt_R^0(A')$ in terms of the solution of the
linear equation
\[
              \vec\beta=\vec x M_1 .
\]
This equation has a unique solution $\vec x=(x_1,\ldots,x_n)$
over the total ring of fractions $Q$ of $R$. If $M_1^{(i)}$
denotes the matrix obtained by replacing the $i$-th row of $M_1$
by $\vec\beta$, then Cramer's rule gives
\[
 x_i=\frac{\det M_1^{(i)}}{\det M_1},\qquad
 \Omega x_i=\det M_1^{(i)}\in R .
\]
A minor of order $n$ of $M_2$ is obtained by deleting a single row.
Deleting the last row gives $\Omega$, and deleting the $i$-th row,
for $1\leq i\leq n$, gives $(-1)^{n-i}\det M_1^{(i)}$. Thus
\[
\begin{aligned}
 \Fitt_R^0(A')
  &=\langle\Omega,\det M_1^{(1)},\ldots,\det M_1^{(n)}\rangle_R\\
  &=\langle\Omega,\Omega x_1,\ldots,\Omega x_n\rangle_R\\
  &=\Omega\langle1,x_1,\ldots,x_n\rangle_R .
\end{aligned}
\]
Here $\langle1,x_1,\ldots,x_n\rangle_R$ denotes the fractional ideal
of $R$ generated by the indicated elements of $Q$.
By the observation at the beginning of this subsection, we get
\[
 \delta\Omega\langle1,x_1,\ldots,x_n\rangle_R
 =\delta\Fitt_R^0(A')
 \subseteq\Omega\Ann_R(A).
\]
Cancelling $\Omega$ gives the inclusion
\begin{equation}\label{eq:alg-fractional}
 \delta\langle1,x_1,\ldots,x_n\rangle_R\subseteq\Ann_R(A).
\end{equation}

We are now in a position to consider the higher Fitting ideals
of $A'$. Suppose first that $1\leq r<n$ and put $t=n-r$. Looking
at the shape of $M_2$, we divide its minors of order $t$ into two
kinds. Those of the first kind are obtained by choosing all $t$
rows from $M_1$, and therefore belong to $\Fitt_R^r(P')$.
Those of the second kind have as their last row the restriction of
$\vec\beta$ to the chosen columns.

\smallskip
\noindent\emph{Claim.} Every minor of the second kind belongs to
$\langle x_1,\ldots,x_n\rangle_R\Fitt_R^r(P')$.

\smallskip
Granting the claim for the moment, we have
\[
 \Fitt_R^r(A')\subseteq
 \Fitt_R^r(P')+\langle x_1,\ldots,x_n\rangle_R\Fitt_R^r(P')
 =\langle1,x_1,\ldots,x_n\rangle_R\Fitt_R^r(P').
\]
Multiplying both sides by $(\delta)$ and using \eqref{eq:alg-fractional}
gives
\[
 \Fitt_R^r(A')\Fitt_R^0(P)
 \subseteq \delta\langle1,x_1,\ldots,x_n\rangle_R\Fitt_R^r(P')
 \subseteq\Ann_R(A)\Fitt_R^r(P').
\]
If $r\geq n$, both higher Fitting ideals are $R$, and the required
inclusion $(\delta)\subseteq\Ann_R(A)$ follows from $A\subseteq P$.

It remains to prove the claim. Choose row indices
$c_1<\cdots<c_{t-1}$ in $\{1,\ldots,n\}$ and column indices
$d_1<\cdots<d_t$ in the same set. A minor of the second kind is
of the form
\[
 \eta=\begin{vmatrix}
    \alpha_{c_1d_1}&\cdots&\alpha_{c_1d_t}\\
    \vdots&&\vdots\\
    \alpha_{c_{t-1}d_1}&\cdots&\alpha_{c_{t-1}d_t}\\
    \beta_{d_1}&\cdots&\beta_{d_t}
    \end{vmatrix}.
\]
Let $\eta_i$ be the determinant obtained by omitting the last row
and the $i$-th column, with the empty determinant equal to $1$
when $t=1$. Expanding along the last row and recalling that
$\beta_{d_i}=\sum_{k=1}^n x_k\alpha_{kd_i}$, we get
\[
 \begin{aligned}
 \eta
 &=\sum_{i=1}^t(-1)^{t+i}\beta_{d_i}\eta_i\\
 &=\sum_{i=1}^t(-1)^{t+i}
       \left(\sum_{k=1}^n x_k\alpha_{kd_i}\right)\eta_i\\
 &=\sum_{k=1}^n x_k
       \left(\sum_{i=1}^t(-1)^{t+i}\alpha_{kd_i}\eta_i\right).
 \end{aligned}
\]
The inner sum is the expansion of the same determinant with the
last row replaced by $(\alpha_{kd_1},\ldots,\alpha_{kd_t})$.
If $k$ is one of the $c_j$, two rows coincide. Otherwise, after
interchanging rows if necessary, we obtain up to sign a minor of
order $t$ of $M_1$. Thus each inner sum belongs to $\Fitt_R^r(P')$.
This proves the claim and completes the proof of the proposition.
\end{proof}

We recover the result of the second author's dissertation by
specializing to the group ring $\Zp[G]$.

\begin{specialcase}[{\cite[Proposition~5.3]{Y}}]
Under the hypotheses of Proposition~\ref{prop:BCG}, assume further
that $P$ is cyclic over $R$. Then, for every $r\geq1$,
\[
 \Fitt_R^r(A')\Fitt_R^0(P)
   \subseteq\Fitt_R^0(A^\vee)\Fitt_R^r(P').
\]
\end{specialcase}
\begin{proof}
By Corollary~\ref{cor:alg-regular} and Lemma~\ref{lem:cyclic},
$P\simeq R/(\delta)$ for a non-zero-divisor $\delta$. Moreover,
$P'$ admits a strong quadratic presentation by
Proposition~\ref{prop:CT}. Dualizing $A\hookrightarrow P$ gives
a surjection $P^\vee\twoheadrightarrow A^\vee$. Since
$P^\vee\simeq P$ by Lemma~\ref{lem:alg-selfdual}, $A^\vee$ is
cyclic. With our convention on the action of $R$ on the dual,
\[
 \Fitt_R^0(A^\vee)=\Ann_R(A^\vee)=\Ann_R(A).
\]
The last equality follows from the perfect pairing of $A$ with
$A^\vee$. The assertion now follows from Proposition~\ref{prop:weighted}.
\end{proof}

\begin{example}\label{ex:alg-equal}
To illustrate equality, we first work over $\Z$ with the usual finite
dual $\Hom_{\Z}(-,\Q/\Z)$. Take
\[
 \begin{aligned}
 A&=\Z/2\Z, & P&=\Z/22\Z\simeq\Z/2\Z\oplus\Z/11\Z,\\
 A'&=(\Z/55\Z)^2, & P'&=\Z/11\Z\oplus(\Z/55\Z)^2 .
 \end{aligned}
\]
The map $P\to P'$ projects onto $\Z/11\Z$ and includes this summand
in $P'$, giving an exact sequence of the form \eqref{eq:alg-four}.
We have $\Fitt_{\Z}^1(P')=(605)$ and $\Fitt_{\Z}^1(A')=(55)$.
Thus
\[
 \Fitt_{\Z}^1(A')\Fitt_{\Z}^0(P)
   =(55\cdot22)=(1210)=(2\cdot605)
   =\Fitt_{\Z}^0(A^\vee)\Fitt_{\Z}^1(P').
\]
\end{example}

\begin{example}\label{ex:alg-strict}
Return to $R=\Zp[G]$. Choose non-zero-divisors $r_1,r_2,r_3,r_4$
in $R$ with $r_1+r_2=1$. As in the preceding example, put
\[
 A=R/(r_1),\quad P=R/(r_1r_2),\quad
 A'=R/(r_3)\oplus R/(r_4),\quad P'=R/(r_2)\oplus A'.
\]
Using $P\simeq A\oplus R/(r_2)$ we obtain \eqref{eq:alg-four}.
By Lemmas~\ref{lem:alg-direct} and~\ref{lem:alg-selfdual},
\[
 \begin{aligned}
 \Fitt_R^1(A')\Fitt_R^0(P)&=(r_1r_2r_3,r_1r_2r_4),\\
 \Fitt_R^0(A^\vee)\Fitt_R^1(P')&=(r_1r_2r_3,r_1r_2r_4,r_1r_3r_4).
 \end{aligned}
\]
For instance, take $r_1=1-p^2$, $r_2=p^2$ and $r_3=r_4=p$.
The two ideals are then $(p^3)$ and $(p^2)$, respectively.
Thus the inclusion of Proposition~\ref{prop:weighted} can be strict
even for $r=1$.
\end{example}

\subsection{A sum formula for higher Fitting ideals}\label{sec:sum}

In Proposition~\ref{prop:weighted} we considered a single four-term
exact sequence. In the application to Conjecture~\ref{conj:module},
we have a family of surjections onto the same module. Moreover, the
equality of the zeroth Fitting ideals in \eqref{eq:zero} is already
known. This leads us to the following purely algebraic statement.

\begin{theorem}[Sum formula]\label{thm:proposed}
Let $R$ be a commutative Noetherian ring with total ring of fractions $Q$.
Let $(\varphi_i:P_i\twoheadrightarrow A)_{i\in I}$ be a nonempty family of
surjections of finitely generated $R$-modules with cyclic kernels,
possibly zero. Assume that
\[
       \pd_R(P_i)\leq1\qquad\text{and}\qquad P_i\otimes_R Q=0
       \qquad\text{for every }i\in I.
\]
If
\[
             \Fitt_R^0(A)=\sum_{i\in I}\Fitt_R^0(P_i),
\]
then the same family satisfies
\[
             \Fitt_R^r(A)=\sum_{i\in I}\Fitt_R^r(P_i)
             \qquad\text{for every }r\geq1 .
\]
\end{theorem}

We first make an observation concerning the choice of generators
in a strong quadratic presentation. Choose a finite set of generators
of $P_i$. Since $P_i\otimes_R Q=0$, each generator is annihilated
by a non-zero-divisor of $R$. The product of these non-zero-divisors
annihilates $P_i$.

Localize at a maximal ideal of $R$ and continue to write $R$ for the
resulting local ring. The above element remains a non-zero-divisor
in $R$. Given any surjection $R^a\twoheadrightarrow P_i$, its kernel
is projective, since $\pd_R(P_i)\leq1$, and is therefore free.
Upon inverting the above element, the inclusion of the kernel in
$R^a$ becomes an isomorphism. Thus the kernel has rank $a$, and
the determinant of its inclusion is a non-zero-divisor. In particular,
we may prescribe the generators of $P_i$ in a strong quadratic
presentation.

The following lemma will allow us to use the same rows of relations
on the generators of $A$ in the presentations of several $P_i$.

\begin{lemma}\label{lem:matrix}
Let $(R,\mathfrak m,k)$ be a local Noetherian ring and $L$ a
finitely generated $R$-module. Let $u_1,\ldots,u_n$ and
$v_1,\ldots,v_n$ be two lists of generators of $L$. Then there
is an $M\in\GL_n(R)$ such that $M\vec u=\vec v$, where
$\vec u=(u_1,\ldots,u_n)^{\mathrm T}$ and
$\vec v=(v_1,\ldots,v_n)^{\mathrm T}$.
\end{lemma}
\begin{proof}
Let $s=\dim_k(L/\mathfrak mL)$. We may assume $s>0$, for otherwise
$L=0$ by Nakayama's lemma. In each list choose $s$ elements whose
images form a basis of $L/\mathfrak mL$. They generate $L$. By
permuting the entries and subtracting linear combinations of the
chosen generators from the remaining entries, we obtain
$U,V\in\GL_n(R)$ such that
\[
 U\vec u=(u'_1,\ldots,u'_s,0,\ldots,0)^{\mathrm T},\qquad
 V\vec v=(v'_1,\ldots,v'_s,0,\ldots,0)^{\mathrm T}.
\]
Choose a matrix $M_s$ which carries the column of the $u'_i$ to
that of the $v'_i$. Its reduction modulo $\mathfrak m$ is a change
of basis, so $\det(M_s)$ is a unit. We can therefore take
$M=V^{-1}\operatorname{diag}(M_s,I_{n-s})U$.
\end{proof}

We would like to point out how we shall use the hypothesis on the
initial Fitting ideals. Locally, we first choose $P_0,\ldots,P_{s-1}$
so that the generators of their respective initial Fitting ideals
form a minimal generating set for $\Fitt_R^0(A)$. We then use $P_0$
to construct a presentation of $A$. It is the minimality of the
chosen set that will allow us to make a single change of basis in
the presentations of $P_0,\ldots,P_{s-1}$.

\begin{proof}[Proof of Theorem~\ref{thm:proposed}]
Since Fitting ideals are compatible with localization by
Lemma~\ref{lem:base}, and localization commutes with sums of ideals,
it suffices to prove the equality after localizing at each maximal
ideal of $R$. We may therefore assume that $(R,\mathfrak m,k)$ is
a local ring. We continue to denote its total ring of fractions by $Q$.

Put $K_i=\ker(\varphi_i)$. By Lemma~\ref{lem:surj}, we have
\[
 \sum_{i\in I}\Fitt_R^r(P_i)\subseteq\Fitt_R^r(A)
 \qquad(r\geq0).
\]
If one of the $K_i$ is zero, then $P_i\simeq A$ and equality follows
immediately. We may thus assume that $K_i\ne0$ for all $i\in I$.
For each $i$ choose a generator $k_i$ of $K_i$.

Put $Y=\Fitt_R^0(A)$ and let $s=\dim_k(Y/\mathfrak mY)$ be the
minimal number of generators of $Y$. By the observation preceding
Lemma~\ref{lem:matrix}, each $\Fitt_R^0(P_i)$ is generated by a
non-zero-divisor, say $g_i$. By hypothesis,
\[
                  Y=\sum_{i\in I} Rg_i .
\]
In particular, $Y\ne0$ and $s\geq1$. The images of the $g_i$ span
$Y/\mathfrak mY$. After relabelling, we may assume that the classes
of $g_0,\ldots,g_{s-1}$ form a basis of this vector space. By
Nakayama's lemma, these elements generate $Y$.

We fix a strong quadratic presentation of $P_0$,
\[
 0\longrightarrow R^h\xrightarrow{M}R^h
       \xrightarrow{\pi}P_0\longrightarrow0,
\]
and put $\Omega=\det M$. Let $p_1,\ldots,p_h$ be the generators
of $P_0$ given by $\pi$, and let $a_j=\varphi_0(p_j)$ for
$1\leq j\leq h$. Denote by $L$ the kernel of
$\varphi_0\circ\pi:R^h\twoheadrightarrow A$. Choose a row
$\vec\beta=(\beta_1,\ldots,\beta_h)$ such that
\[
                  k_0=\sum_{j=1}^h\beta_jp_j .
\]
As in the proof of Proposition~\ref{prop:weighted}, we have
$L=\ker\pi+R\vec\beta$. Indeed, if $\vec u\in L$, then
$\pi(\vec u)=b k_0$ for some $b\in R$, so that
$\vec u-b\vec\beta\in\ker\pi$. Conversely, both $\ker\pi$ and
$\vec\beta$ are contained in $L$. Thus the rows of
\[
                 W=\begin{pmatrix}\vec\beta\\ M\end{pmatrix}
\]
generate $L$, and $W$ gives a presentation
$R^{h+1}\to R^h\to A\to0$. In particular, $Y$ is generated by the
$h+1$ maximal minors of $W$, whence $s\leq h+1$.

We number the rows of $W$ from $0$ to $h$. Let $E=R^{(h+1)\times1}$
be the free module of column vectors with standard basis
$e_0,\ldots,e_h$. Define an $R$-linear map
\[
 \lambda:E\longrightarrow Y,\qquad
 c\longmapsto\det(c\mid W),
\]
where $(c\mid W)$ is the matrix obtained by adjoining $c$ to $W$
as its first column. Expanding along this column, we see that
$\lambda(e_j)$ is $(-1)^j$ times the minor obtained by omitting
row $j$ of $W$. Thus $\lambda$ is surjective.

As in the proof of Proposition~\ref{prop:weighted}, put
\[
 x=\vec\beta M^{-1}=(x_1,\ldots,x_h)\in Q^{1\times h},
 \qquad y=(1,-x).
\]
Then $yW=\vec\beta-xM=0$. We have $\lambda(e_0)=\Omega$. For
$1\leq j\leq h$, let $M^{(j)}$ be the matrix obtained by replacing
row $j$ of $M$ by $\vec\beta$. Moving $\vec\beta$ past the first
$j-1$ rows of $M$ and applying Cramer's rule, we obtain
\[
 \lambda(e_j)=(-1)^j(-1)^{j-1}\det M^{(j)}=-\Omega x_j .
\]
It follows that, for $c=(r_0,\ldots,r_h)^{\mathrm T}$,
\[
 \lambda(c)=\Omega r_0-\sum_{j=1}^h\Omega x_jr_j=\Omega y c .
\]

We now construct presentations of $P_0,\ldots,P_{s-1}$ in which
the last $h$ columns are the same. For $i=0$, put $c_0=e_0$. Then
\[
 N_0=(c_0\mid W)=
      \begin{pmatrix}1&\vec\beta\\0&M\end{pmatrix}
\]
presents $P_0$. Indeed, we have simply adjoined $-k_0$ to the
generators $p_1,\ldots,p_h$ and the relation
$-k_0+\sum_{j=1}^h\beta_jp_j=0$ to the relations given by $M$.

For each $1\leq i<s$, lift $a_1,\ldots,a_h$ to elements
$\widetilde a_1^i,\ldots,\widetilde a_h^i$ of $P_i$. Since the
$a_j$ generate $A$ and $K_i=Rk_i$, the elements
\[
                   k_i,\widetilde a_1^i,\ldots,\widetilde a_h^i
\]
generate $P_i$. Choosing a strong quadratic presentation on these
generators, we obtain a matrix
\[
 N_i=(c_i\mid W_i),\qquad c_i\in E,\quad
 W_i\in R^{(h+1)\times h}.
\]

We claim that the rows of $W_i$ generate $L$. Applying $\varphi_i$
to each relation given by a row of $N_i$, we see that the
corresponding row of $W_i$ belongs to $L$. Conversely, let
$(r_1,\ldots,r_h)\in L$. Then
\[
 \sum_{j=1}^h r_j a_j=0\quad\text{in }A,\qquad
 \sum_{j=1}^h r_j\widetilde a_j^i=r_0 k_i
       \quad\text{in }P_i
\]
for some $r_0\in R$. Thus $(-r_0,r_1,\ldots,r_h)$ is a relation
on the chosen generators of $P_i$ and is an $R$-linear combination
of the rows of $N_i$. Taking the last $h$ coordinates, we see that
$(r_1,\ldots,r_h)$ is the same linear combination of the rows
of $W_i$. This proves the claim.

The rows of $W_i$ and those of $W$ are therefore two lists of
$h+1$ generators of $L$. By Lemma~\ref{lem:matrix}, there exists
$T_i\in\GL_{h+1}(R)$ such that $T_iW_i=W$. Replacing $N_i$ by
$T_iN_i$ and $c_i$ by $T_ic_i$, we have, for every $0\leq i<s$,
\[
 N_i=(c_i\mid W),\qquad
 \Fitt_R^0(P_i)=(d_i),\qquad d_i=\det N_i=\lambda(c_i).
\]
In particular, $d_0=\Omega$.

Let $\bar c_i$ be the image of $c_i$ in $E/\mathfrak mE$. We claim
that $\bar c_0,\ldots,\bar c_{s-1}$ are linearly independent over
$k$. Indeed, $d_i$ and $g_i$ generate the same principal ideal and
hence differ by a unit. Thus the classes of $d_0,\ldots,d_{s-1}$
still form a basis of $Y/\mathfrak mY$. The induced map
\[
 \bar\lambda:E/\mathfrak mE\longrightarrow Y/\mathfrak mY
\]
sends $\bar c_i$ to the class of $d_i$. Applying $\bar\lambda$ to
any linear relation among the $\bar c_i$ gives a relation with the
same coefficients among these basis elements. Hence all the
coefficients are zero.

Complete $\bar c_0,\ldots,\bar c_{s-1}$ to a basis of
$E/\mathfrak mE$ and lift the additional basis elements to columns
$c_s,\ldots,c_h$ of $E$. Then
\[
                  C=(c_0\mid c_1\mid\cdots\mid c_h)
\]
is invertible, since its determinant is nonzero modulo $\mathfrak m$.
For each $s\leq j\leq h$, write
\[
 \lambda(c_j)=\sum_{i=0}^{s-1}f_{ji}d_i,\qquad f_{ji}\in R,
\]
and replace $c_j$ by $c_j-\sum_{i=0}^{s-1}f_{ji}c_i$.
These elementary column operations leave the first $s$ columns
unchanged and preserve the invertibility of $C$. By construction,
the remaining columns now belong to $\ker\lambda$. Since
$\lambda(c)=\Omega yc$, we obtain
\begin{equation}\label{eq:cancel}
              \Omega yC=(\Omega,d_1,\ldots,d_{s-1},0,\ldots,0).
\end{equation}

Lastly, put $W'=C^{-1}W$ and $N_i'=C^{-1}N_i$ for $0\leq i<s$.
Since $C^{-1}c_i=e_i$, we have
\[
                         N_i'=(e_i\mid W').
\]
Since left multiplication by $C^{-1}$ preserves the submodule
generated by the rows of each matrix, $W'$ still presents $A$
and $N_i'$ still presents $P_i$. Let $w_0,\ldots,w_h$ be the rows of $W'$.
Multiplying \eqref{eq:cancel} on the right by $W'$ and recalling
that $CW'=W$ and $yW=0$, we obtain
\begin{equation}\label{eq:lineardep}
       \Omega w_0+\sum_{i=1}^{s-1}d_iw_i
          =\Omega yCW'=\Omega yW=0 .
\end{equation}

We are now in a position to compare the higher Fitting ideals.
If $r\geq h$, then $\Fitt_R^r(A)=\Fitt_R^r(P_0)=R$, since both
modules are generated by $h$ elements. Suppose that $1\leq r<h$
and put $t=h-r$. Let $U$ be a submatrix of $W'$ of order $t$,
and let $J$ be its set of column indices. Write $w_{i,J}$ for the
restriction of $w_i$ to these columns. As in the proof of
Proposition~\ref{prop:weighted}, we distinguish two kinds of minors.

\begin{itemize}
\item \emph{Row $i$ is omitted for some $0\leq i<s$.}
In $N_i'=(e_i\mid W')$, we border $U$ by adjoining row $i$ and
the first column. Placing row $i$ first and expanding along the
first column, we obtain
\[
              \det\begin{pmatrix}
                 1 & w_{i,J}\\
                 0 & U
              \end{pmatrix}=\det U .
\]
Thus, up to sign, $\det U$ is a minor of order
$t+1=(h+1)-r$ of $N_i'$. Hence $\det U\in\Fitt_R^r(P_i)$.

\item \emph{All the rows $w_0,\ldots,w_{s-1}$ are selected.}
Restricting \eqref{eq:lineardep} to the columns in $J$ gives
\[
                 \Omega w_{0,J}+\sum_{i=1}^{s-1}d_iw_{i,J}=0 .
\]
Replace the row $w_{0,J}$ of $U$ by the left hand side of this
equality. The resulting determinant is zero. By multilinearity it
is also equal to $\Omega\det U$, since each term involving a
$w_{i,J}$ with $1\leq i<s$ has two equal rows. As $\Omega$ is a
non-zero-divisor, we conclude that $\det U=0$.
\end{itemize}

Since the minors of order $t$ of $W'$ generate $\Fitt_R^r(A)$, we have
\[
 \Fitt_R^r(A)
 \subseteq\sum_{i=0}^{s-1}\Fitt_R^r(P_i)
 \subseteq\sum_{i\in I}\Fitt_R^r(P_i)
 \subseteq\Fitt_R^r(A),
\]
where the last inclusion follows from Lemma~\ref{lem:surj}.
This proves the desired equality at every maximal ideal and hence
over the original ring.
\end{proof}

\section{Iwasawa modules and the algebraic higher Coates--Sinnott
conjecture}\label{sec:main}

We first prove a sum formula for the higher Fitting ideals of
$(\XS^+)^*(1)$ over the Iwasawa algebra. In applying
Theorem~\ref{thm:proposed}, the main point is to verify the equality
of the initial Fitting ideals. We do this by comparing the Tate
modules obtained by smoothing at two primes, first separately and
then together. We shall then deduce Conjecture~\ref{conj:module}
by Tate twisting and co-descent.

We retain the hypotheses of Theorem~\ref{thm:cs}. As in
\sref{sec:emc}, we adjoin $S_p$ to $S$ if necessary. This leaves
$\OKS[1/p]$ and the admissible sets $T$ unchanged. We write
$\mathcal V$ for the set of finite primes of $F$ outside $S\cup S_p$.
Thus $T$ runs through the finite nonempty subsets of $\mathcal V$.

\subsection{Higher Fitting ideals of Iwasawa modules}\label{sec:infinite}

Assume for the moment that $\mu_p\subseteq K$. We use the notation
of \sref{sec:emc} and put
\[
 \Lambda=\Lambda_K^-,\qquad
 \mathcal Y_1=(\XS^+)^*(1),\qquad
 V_v=V_{\{v\}},\qquad
 \mathfrak a=\Ann_\Lambda(\Zp(1)).
\]
For $v\in\mathcal V$, let $\sigma_v$ denote the arithmetic Frobenius
at $v$ in $\GG_K$ and put
\[
 d_v=e_1\delta_{v,\Kc/F}(0)=e_1\bigl(1-(\Nm v)\sigma_v^{-1}\bigr).
\]
We have
\begin{equation}\label{eq:tower-ann}
                 \mathfrak a=\langle d_v\mid v\in\mathcal V\rangle_\Lambda .
\end{equation}
Indeed, if $I_{\GG_K}$ denotes the augmentation ideal of $\Lambda_K$,
the kernel of evaluation at $\kappa$ is $t_{-1}(I_{\GG_K})$.
Projecting to $\Lambda$ gives $\mathfrak a$. Since
$d_v=e_1(\Nm v)\sigma_v^{-1}t_{-1}(\sigma_v-1)$, the same
Chebotarev argument as in \sref{sec:analytic4} gives
\eqref{eq:tower-ann}. We have used here that $\Lambda_K$ is finite
free over $\Zp[[\Gm]]$. Thus $\Lambda$ is Noetherian, and each
ideal is closed, being the image of a finite product of copies of
the compact ring $\Lambda$. In particular, finitely many of the
$d_v$ generate $\mathfrak a$.

\begin{theorem}\label{thm:infinite}
Let $\mathcal V_*\subseteq\mathcal V$ be any nonempty set such that
$\mathfrak a=\langle d_v\mid v\in\mathcal V_*\rangle_\Lambda$.
Then, for every $r\geq0$,
\begin{equation}\label{eq:inf}
 \Fitt_\Lambda^r(\mathcal Y_1)
 =\sum_{v\in\mathcal V_*}\Fitt_\Lambda^r(V_v)
 =\sum_{v\in\mathcal V}\Fitt_\Lambda^r(V_v)
 =\sum_T\Fitt_\Lambda^r(V_T).
\end{equation}
\end{theorem}

\begin{proof}
Write $\mathcal D_v=T_p(\Delta_{\Kc,\{v\}})^-$. By the local
calculation of \cite[Lemma~5.22]{GP}, we have
$\mathcal D_v\simeq\Lambda/d_v\Lambda$. Twisting
\eqref{eq:tower} by $1-n$ gives
\begin{equation}\label{eq:unsmoothed}
 0\longrightarrow\Zp(1)\xrightarrow{\iota_T}
 \bigoplus_{v\in T}\mathcal D_v
 \longrightarrow V_T\longrightarrow\mathcal Y_1\longrightarrow0.
\end{equation}
Here $\iota_T$ is induced by the diagonal map on roots of unity.
In particular, for $T=\{v\}$ we obtain a surjection
$\varphi_v:V_v\twoheadrightarrow\mathcal Y_1$ with cyclic kernel.

We first check the two conditions on $V_v$ in
Theorem~\ref{thm:proposed}. By Theorem~\ref{thm:pd},
$\pd_\Lambda(V_v)\leq1$. Moreover, $V_v$ is free of finite rank
over $\Zp$. If $\gamma$ is a topological generator of $\Gm$ and
$f_v(X)$ is the characteristic polynomial of $\gamma$ acting on
$V_v$, then $f_v(\gamma)$ annihilates $V_v$. It is nonzero in
$\Zp[[\Gm]]\simeq\Zp[[\gamma-1]]$ and acts injectively on
$\Lambda$, since the latter is a direct summand of $\Lambda_K$.
Thus $V_v$ vanishes upon tensoring with the total ring of fractions
of $\Lambda$.

For brevity, write $F(M)=\Fitt_\Lambda^0(M)$. We claim that
\begin{equation}\label{eq:tower-bound}
                  d_v F(\mathcal Y_1)\subseteq\mathfrak a F(V_v).
\end{equation}
Indeed, the preceding paragraph shows that, locally at each maximal
ideal of $\Lambda$, $V_v$ admits a strong quadratic presentation
whose determinant is a non-zero-divisor, as explained before
Lemma~\ref{lem:matrix}. Apply the observation in
\sref{sec:cyclic-four} to \eqref{eq:unsmoothed} with $T=\{v\}$
at each such localization. Since $\Zp(1)$ is cyclic, its annihilator
localizes to the annihilator of the localized module. This proves
\eqref{eq:tower-bound}.

We now compare two distinct primes $v,w\in\mathcal V$. We shall show
that
\begin{equation}\label{eq:two-primes}
             d_w F(V_v)=F(V_{\{v,w\}})=d_v F(V_w).
\end{equation}
Forgetting the congruence condition at the primes above $w$ induces
a map $V_{\{v,w\}}\to V_v$. By the construction of
\eqref{eq:unsmoothed} (see \cite[Remark~3.10]{GP}), we have a
commutative diagram with exact rows
\[
\begin{CD}
0 @>>> \Zp(1) @>>> \mathcal D_v\oplus\mathcal D_w @>>> V_{\{v,w\}}
     @>>> \mathcal Y_1 @>>> 0\\
@. @| @VV{\mathrm{pr}_v}V @VVV @| @.\\
0 @>>> \Zp(1) @>>> \mathcal D_v @>>> V_v @>>> \mathcal Y_1 @>>> 0 .
\end{CD}
\]
The induced map between the kernels of the two surjections onto
$\mathcal Y_1$ is
\[
 \frac{\mathcal D_v\oplus\mathcal D_w}
      {\iota_{\{v,w\}}(\Zp(1))}
   \longrightarrow
 \frac{\mathcal D_v}{\iota_{\{v\}}(\Zp(1))},
 \qquad [(x,y)]\longmapsto [x].
\]
This projection is surjective. Each element in its kernel has a
representative of the form $(0,y)$, obtained by subtracting a
diagonal element. The representative is unique since
$\iota_{\{v\}}$ is injective. The snake lemma therefore gives
\[
 0\longrightarrow\mathcal D_w\longrightarrow V_{\{v,w\}}
     \longrightarrow V_v\longrightarrow0.
\]
Locally, the quotient $V_v$ admits a strong quadratic presentation.
Multiplicativity of initial Fitting ideals in this case
\cite[Chap.~3]{N} gives $F(V_{\{v,w\}})=d_wF(V_v)$. Interchanging
$v$ and $w$ proves \eqref{eq:two-primes}. In particular,
$d_w F(V_v)=d_v F(V_w)$, an identity which also holds when $w=v$.

Fix $v\in\mathcal V_*$. By \eqref{eq:tower-bound}, the choice of
$\mathcal V_*$ and the last identity, we have
\[
\begin{aligned}
 d_v F(\mathcal Y_1)
 &\subseteq\mathfrak a F(V_v)
   =\sum_{w\in\mathcal V_*}d_w F(V_v)\\
 &=d_v\sum_{w\in\mathcal V_*}F(V_w)
   \subseteq d_v F(\mathcal Y_1).
\end{aligned}
\]
The last inclusion follows from the surjections $\varphi_w$.
Thus it suffices to cancel the single factor $d_v$.
Let $b$ be the order of the image of $\sigma_v$ in $G$. We have
\[
 d_v\sum_{a=0}^{b-1}(\Nm v)^a\sigma_v^{-a}
       =e_1\bigl(1-(\Nm v)^b\sigma_v^{-b}\bigr).
\]
Since $\sigma_v^b\in\Gm$, the element in parentheses belongs to
$\Zp[[\Gm]]$. Its augmentation is $1-(\Nm v)^b\ne0$, so it acts
injectively on $\Lambda$. Hence $d_v$ is a non-zero-divisor in
$\Lambda$, and we conclude that
\[
                 F(\mathcal Y_1)=\sum_{w\in\mathcal V_*}F(V_w).
\]

We may now apply Theorem~\ref{thm:proposed} to the family
$(\varphi_v)_{v\in\mathcal V_*}$. This gives the first equality
in \eqref{eq:inf} for every $r\geq1$. The remaining equalities
follow from Lemma~\ref{lem:surj}, since every $V_T$ surjects onto
$\mathcal Y_1$ and the sum over $T$ includes all singletons.
\end{proof}

\subsection{Co-descent and the algebraic higher Coates--Sinnott conjecture}
\label{sec:codescent}

We now return to an arbitrary $K$ as in Theorem~\ref{thm:cs}. Put
$\widetilde K=K(\mu_p)$ and $U=\Gal(\widetilde K/K)$. Choose
$\mathcal V_*$ as in Theorem~\ref{thm:infinite} for $\widetilde K/F$.
We shall keep this set of primes fixed as we vary both the twist
and the layer of the cyclotomic tower.

Let $n\geq2$. We first work over $\widetilde K_\infty$, with all
the modules in \eqref{eq:unsmoothed} formed over this field.
Twisting by $n-1$ turns the last term into
\[
 \mathcal Y_1(n-1)=
   (\mathfrak X_S^+)^*(n)\simeq(\mathfrak X_S^+(-n))^*=\mathcal Y .
\]
Here we have used the contragredient action on the dual.
On Fitting ideals the twist is given by $t_{1-n}$, which carries
$e_1$ to $e_n$. Since $\widetilde K/K$ has degree prime to $p$
and $\Kc/K$ is pro-$p$, we have $\widetilde K\cap\Kc=K$.
Restriction therefore identifies $\Gal(\widetilde K_\infty/\Kc)$
with $U$. We take $U$-coinvariants \emph{after} twisting and denote
the resulting modules by $\mathcal Y$ and $V_T(n-1)$, according
to the convention of \sref{sec:twists}. By Lemma~\ref{lem:base},
\eqref{eq:inf} gives
\begin{equation}\label{eq:twisted-inf}
\begin{aligned}
 \Fitt_{\Lambda_K}^r(\mathcal Y)
 &=\sum_{v\in\mathcal V_*}\Fitt_{\Lambda_K}^r\bigl(V_v(n-1)\bigr)\\
 &=\sum_{v\in\mathcal V}\Fitt_{\Lambda_K}^r\bigl(V_v(n-1)\bigr)
   =\sum_T\Fitt_{\Lambda_K}^r\bigl(V_T(n-1)\bigr)
 \qquad(r\geq0).
\end{aligned}
\end{equation}
Indeed, this argument gives the equality over $e_n\Lambda_K$.
On the complementary factor all the modules vanish, so their
Fitting ideals are the unit ideal at every index.
This proves \cite[Conjecture~6.1]{Y}.

Let $K_m$ denote the $m$-th layer of $\Kc/K$, with $K_0=K$, and put
\[
 \Gamma_m=\Gal(\Kc/K_m),\qquad G_m=\Gal(K_m/F),\qquad
 R^{(m)}=\Zp[G_m],\qquad R_n^{(m)}=e_n R^{(m)} .
\]
In particular, $R^{(0)}=R$ and $R_n^{(0)}=R_n$.
Write $\widetilde K_m=K_m(\mu_p)$ and
$\widetilde\Gamma_m=\Gal(\widetilde K_\infty/\widetilde K_m)$.
For a finite layer $J$ we write $P_{T,n}(J)$ for the module
attached to $J/F$ and $P_{v,n}(J)=P_{\{v\},n}(J)$.

\begin{lemma}\label{lem:descent}
For each $m\geq0$ we have isomorphisms of $R^{(m)}$-modules
\[
 \mathcal Y_{\Gamma_m}\simeq A_{K_m,n},\qquad
 (V_T(n-1))_{\Gamma_m}\simeq P_{T,n}(K_m),\qquad
 \bigl(W_n(\widetilde K_m)\bigr)_U\simeq W_n(K_m).
\]
Moreover, the restriction map
$\pi_m:\Zp[\Gal(\widetilde K_m/F)]\to R^{(m)}$ carries
$C_{\widetilde K_m}$ onto $C_{K_m}$.
\end{lemma}
\begin{proof}
Restriction identifies $\Gal(\widetilde K_m/K_m)$ with $U$ and
$\widetilde\Gamma_m$ with $\Gamma_m$. Since
$\Gal(\widetilde K_\infty/K_m)=U\times\widetilde\Gamma_m$,
for any $\Lambda_{\widetilde K}$-module $M$ we have
\[
 (M_U)_{\Gamma_m}\simeq M_{\Gal(\widetilde K_\infty/K_m)}
                 \simeq (M_{\widetilde\Gamma_m})_U .
\]
Taking $\widetilde\Gamma_m$-coinvariants of the two twisted modules
over $\widetilde K_\infty$ gives $A_{\widetilde K_m,n}$ by
\cite[Proposition~6.17]{GP} and $P_{T,n}(\widetilde K_m)$ by
definition. It remains to take $U$-coinvariants at the finite layer.

Since $\#U$ divides $p-1$, taking $U$-invariants is exact
and the norm identifies coinvariants with invariants. The extension
$\widetilde K_m/K_m$ is unramified outside $S$. Hence \'etale
descent, followed by projection to $e_n$ in degree two and passage
to the torsion subgroup in degree one, gives
\[
 (A_{\widetilde K_m,n})_U\simeq A_{K_m,n},\qquad
 \bigl(W_n(\widetilde K_m)\bigr)_U\simeq W_n(K_m).
\]
For $P_{T,n}$ this is the convention of \sref{sec:twists}.
Finally, both modules in degree one are cyclic by Lemma~\ref{lem:ann}.
Their annihilators are their initial Fitting ideals, so base change
along $\pi_m$ gives $\pi_m(C_{\widetilde K_m})=C_{K_m}$.
\end{proof}

\begin{theorem}[Algebraic higher Coates--Sinnott conjecture]\label{thm:full}
Under the hypotheses of Theorem~\ref{thm:cs}, for every $m\geq0$,
$n\geq2$ and $r\geq0$, we have
\begin{equation}\label{eq:full}
\begin{aligned}
 \Fitt_{R_n^{(m)}}^r(A_{K_m,n})
 &=\sum_{v\in\mathcal V_*}\Fitt_{R_n^{(m)}}^r\bigl(P_{v,n}(K_m)\bigr)\\
 &=\sum_{v\in\mathcal V}\Fitt_{R_n^{(m)}}^r\bigl(P_{v,n}(K_m)\bigr)
   =\sum_T\Fitt_{R_n^{(m)}}^r\bigl(P_{T,n}(K_m)\bigr).
\end{aligned}
\end{equation}
In particular, one finite set of primes suffices for all $m$, $n$
and $r$.
\end{theorem}
\begin{proof}
Let $q_m:\Lambda_K\twoheadrightarrow R^{(m)}$ be the natural projection.
For any finitely generated $\Lambda_K$-module $M$ we have
$M\otimes_{\Lambda_K}R^{(m)}\simeq M_{\Gamma_m}$. Thus
Lemma~\ref{lem:base} gives
\[
 q_m\bigl(\Fitt_{\Lambda_K}^r(M)\bigr)
        =\Fitt_{R^{(m)}}^r(M_{\Gamma_m}).
\]
Apply $q_m$ to \eqref{eq:twisted-inf}. Since the image of a sum
of ideals is the sum of their images, Lemma~\ref{lem:descent} gives
the asserted equalities over $R^{(m)}$. Projecting to $R_n^{(m)}$ gives
\eqref{eq:full}. The set $\mathcal V_*$ was chosen over
$\widetilde K_\infty$ before taking any twists or coinvariants,
and it can be chosen finite by \eqref{eq:tower-ann}.
Taking $m=0$ in the equality over $R^{(m)}$ proves
Conjecture~\ref{conj:module}.
\end{proof}

In this direction the passage from the Iwasawa algebra to the
finite group rings uses only base change. For the related question
of computing Fitting ideals of projective limits, we refer to
Greither and Kurihara \cite{GK} and to \cite{PY}.

Another application of base change is obtained by specializing
\eqref{eq:twisted-inf} at a character of $G$.

\begin{corollary}\label{cor:psi}
Suppose that $K\cap F_\infty=F$, so that
$\GG_K\simeq G\times\Gm$. For a character $\psi$ of $G$ put
$\Lambda_\psi=\Zp[\psi][[\Gm]]$ and
$M_\psi=M\otimes_{\Lambda_K}\Lambda_\psi$, where the map
$\Lambda_K\to\Lambda_\psi$ sends $g\gamma$ to $\psi(g)\gamma$
for $g\in G$ and $\gamma\in\Gm$. Then for every $r\geq0$,
\[
 \Fitt_{\Lambda_\psi}^r(\mathcal Y_\psi)
 =\sum_{v\in\mathcal V_*}
       \Fitt_{\Lambda_\psi}^r\bigl((V_v(n-1))_\psi\bigr)
 =\sum_T\Fitt_{\Lambda_\psi}^r\bigl((V_T(n-1))_\psi\bigr).
\]
\end{corollary}
\begin{proof}
Apply Lemma~\ref{lem:base} to \eqref{eq:twisted-inf} along the
indicated homomorphism. In particular, when $\mu_p\subseteq K$,
taking $\psi|_\Delta=\omega^n$ gives \cite[Conjecture~6.2]{Y}.
\end{proof}

\subsection{The choice of auxiliary primes at a fixed layer}
\label{sec:teich}

The primes in $\mathcal V_*$ were chosen to work throughout the
tower. If we fix $K$ and $n$, we can choose the primes using only
the annihilator of $W_n(K)$. We return to the notation
$R=\Zp[G]$, $R_n=e_nR$ and $P_{v,n}=P_{v,n}(K)$.

\begin{corollary}\label{cor:choice}
Let $\mathcal V_0\subseteq\mathcal V$ be a nonempty set such that
\begin{equation}\label{eq:choose}
 e_n C_K=\big\langle e_n\delta_{v,K/F}(1-n)
                           \mid v\in\mathcal V_0\big\rangle_{R_n}.
\end{equation}
Then for every $r\geq0$ we have
\[
 \Fitt_{R_n}^r(A_{K,n})
   =\sum_{v\in\mathcal V_0}\Fitt_{R_n}^r(P_{v,n})
   =\sum_T\Fitt_{R_n}^r(P_{T,n}).
\]
\end{corollary}
\begin{proof}
Put $\delta_v=e_n\delta_{v,K/F}(1-n)$ and write
$F(M)=\Fitt_{R_n}^0(M)$. Twisting \eqref{eq:two-primes} by $n-1$
over $\widetilde K$ and projecting to $R_n$, we obtain
\[
                  \delta_w F(P_{v,n})=\delta_v F(P_{w,n}).
\]
Indeed, $t_{1-n}$ carries $d_v$ to the corresponding smoothing
factor at $1-n$ on the $e_n$-component, by \eqref{eq:twist}.
Now fix $v\in\mathcal V$. By \eqref{eq:full} at $m=r=0$,
Lemma~\ref{lem:ann} and \eqref{eq:choose}, we get
\begin{equation}\label{eq:chosenzero}
\begin{aligned}
 \delta_v F(A_{K,n})
   &=\delta_v\sum_{w\in\mathcal V}F(P_{w,n})
     =\sum_{w\in\mathcal V}\delta_w F(P_{v,n})\\
   &=(e_n C_K)F(P_{v,n})\\
   &=\sum_{w\in\mathcal V_0}\delta_w F(P_{v,n})
     =\delta_v\sum_{w\in\mathcal V_0}F(P_{w,n}).
\end{aligned}
\end{equation}
Since $\delta_v$ is a non-zero-divisor in $R_n$ by the calculation
in the proof of Proposition~\ref{prop:finite}, we may cancel it.
This proves the first equality at index zero.

For every $v\in\mathcal V$, Proposition~\ref{prop:finite} gives
\begin{equation}\label{eq:four-v}
 0\longrightarrow W_n(K)\longrightarrow R_n/\delta_v R_n
 \longrightarrow P_{v,n}\xrightarrow{\varphi_v} A_{K,n}
 \longrightarrow0.
\end{equation}
If $\mu_p\not\subseteq K$, we obtain this sequence by applying
Lemma~\ref{lem:descent} to the sequence over $\widetilde K$.
Taking $U$-coinvariants is exact and carries projective modules to
projective modules. Thus in either case $P_{v,n}$ is finite of
projective dimension at most one over $R_n$, and $\ker\varphi_v$
is cyclic. A power of the non-zero-divisor $p$ annihilates $P_{v,n}$.
We may therefore apply Theorem~\ref{thm:proposed} to
$(\varphi_v)_{v\in\mathcal V_0}$ to obtain the first equality at
all higher indices. The second follows from Theorem~\ref{thm:full}.
\end{proof}

\smallskip
\noindent\emph{The Teichm\"uller component.}
We would like to explain the role of the comparison at index zero.
For $r\geq1$ put
\[
 X=\sum_{v\in\mathcal V}\Fitt_{R_n}^r(P_{v,n}),\qquad
 Y=\Fitt_{R_n}^r(A_{K,n}).
\]
By Proposition~\ref{prop:CT} and projection to $R_n$, each $P_{v,n}$
admits a strong quadratic presentation. Applying
Proposition~\ref{prop:weighted} to \eqref{eq:four-v}, we obtain
\[
 e_n\delta_{v,K/F}(1-n)Y\subseteq
          (e_n C_K)\Fitt_{R_n}^r(P_{v,n}).
\]
Summing over $v$ and using $X\subseteq Y$ gives
$(e_n C_K)X=(e_n C_K)Y$. If $\mu_p\subseteq K$, the prime-to-$p$
part $\Delta$ of $G$ acts on $W_n(K)$ via $\omega^n$. On every
other component of $R_n$ the image of $e_n C_K$ is the unit ideal.
On the $\omega^n$-component the image of $e_n C_K$ need not be
principal, so the equality of the products alone does not justify
cancellation. In \eqref{eq:chosenzero} we use the comparison of
two primes to cancel a single non-zero-divisor at index zero.
Theorem~\ref{thm:proposed} then gives the higher equalities on all
components at once.

\subsection{The algebraic higher Coates--Sinnott conjecture over function fields}
\label{sec:function-fields}

We next apply Theorem~\ref{thm:proposed}
to the Picard $1$-motives considered by Greither and Popescu \cite{GPpic}.
In this setting we can choose the auxiliary primes independently of
both the twist and the coefficient prime. We shall also determine the
least number of primes needed for such a choice.

In this subsection only, let $K/F$ be a finite abelian extension of
global function fields with Galois group $G$. Let $\mathbb F_q$ and
$\mathbb F_{q^c}$ be the exact fields of constants of $F$ and $K$,
respectively. Put
\[
 H=\Gal(K/F\mathbb F_{q^c}),\qquad
 \Gamma=\Gal(K\overline{\mathbb F}_q/K),
\]
and let $d(H)$ denote the least number of generators of $H$. Fix a
finite nonempty set $S$ of primes of $F$ containing all the primes
ramified in $K/F$. As before, $T$ runs through the finite nonempty
sets of primes of $F$ disjoint from $S$.

Let $\cM_{S,T}$ be the Picard $1$-motive of the smooth projective
curve over $\overline{\mathbb F}_q$ with function field
$K\overline{\mathbb F}_q$, with divisors of degree zero supported
above $S$ and reduced modulus supported above $T$, as in
\cite[Definition~2.3 and \S4]{GPpic}. For a prime $\ell\nmid q$
and an integer $n\geq2$, put $R=\Z_\ell[G]$ and
\[
 A=H^2_{\et}(\OKS,\Z_\ell(n)),\qquad
 W=H^1_{\et}(\OKS,\Z_\ell(n)),\qquad
 P_T=\bigl(T_\ell(\cM_{S,T})(n-1)\bigr)_\Gamma .
\]
We write $P_v=P_{\{v\}}$, suppressing $\ell$ and $n$ from the notation.

\begin{theorem}\label{thm:function-fields}
There exists a finite nonempty set $\mathcal V_0$ of primes of $F$
outside $S$ such that, for every $\ell\nmid q$, $n\geq2$ and $r\geq0$,
\begin{equation}\label{eq:ff-sum}
 \Fitt_R^r(A)=\sum_{v\in\mathcal V_0}\Fitt_R^r(P_v)
             =\sum_T\Fitt_R^r(P_T).
\end{equation}
If $H\ne1$, the least possible cardinality of $\mathcal V_0$ is
$d(H)+1$. If $H=1$, it is one if there is a prime of degree one
outside $S$, and two otherwise. The same minimum is obtained if
we fix any one $n\geq2$ and require \eqref{eq:ff-sum} only for
$r=0$ and all $\ell\nmid q$.
\end{theorem}

\begin{proof}
For $v\notin S$, let $\sigma_v$ denote the arithmetic Frobenius
at $v$, let $d_v=[\kappa(v):\mathbb F_q]$ and put
$\delta_v=1-q^{nd_v}\sigma_v^{-1}$. We first recall the exact
sequence of finite $R$-modules
\begin{equation}\label{eq:ff-four}
 0\longrightarrow W\longrightarrow\bigoplus_{v\in T} R/(\delta_v)
 \longrightarrow P_T\longrightarrow A\longrightarrow0
\end{equation}
obtained by Dodge and Popescu \cite[\S5.1, (9)]{DP}. Both middle
terms have projective dimension at most one.

We explain briefly the identifications in \eqref{eq:ff-four}.
Write $D(M)=\Hom_{\Z_\ell}(M,\Q_\ell/\Z_\ell)$ with the
contragredient action $(gf)(x)=f(g^{-1}x)$, as in
\cite[Definition~2.3]{DP}. Thus the local term in \cite[(7)]{DP}
gives
\[
 D\bigl(R/(1-q^{nd_v}\sigma_v)\bigr)\simeq R/(\delta_v),
\]
since dualizing the presentation inverts $\sigma_v$. The duality
of the Picard $1$-motives with $S$ and $T$ interchanged gives
\[
 D\bigl((T_\ell(\cM_{T,S})(-n))_\Gamma\bigr)
       \simeq \bigl(T_\ell(\cM_{S,T})(n-1)\bigr)_\Gamma=P_T
\]
by \cite[Lemma~2.4 and Proposition~4.3]{DP}. The end terms are
identified in \cite[Proposition~3.2]{DP}. For finiteness and the
assertions on projective dimension, see
\cite[Propositions~5.1 and~5.2]{DP} and apply
\cite[Proposition~2.9]{DP} to pass to the duals.

In particular, for $T=\{v\}$ we have a surjection $P_v\to A$ with
cyclic kernel. Since $P_v$ is annihilated by a power of the
non-zero-divisor $\ell$, we may apply Theorem~\ref{thm:proposed}
as soon as we verify the first equality in \eqref{eq:ff-sum} at
index zero. The second equality will then follow from
Lemma~\ref{lem:surj}, since every $P_T$ surjects onto $A$ and
the sum over $T$ includes all singletons.

Write $\theta=\Theta_{S,K/F}(q^{n-1})$, where we use the variable
$u=q^{-s}$ of \cite[\S3.2]{DP}. We have
\begin{equation}\label{eq:ff-initial}
 \Fitt_R^0(A)=\theta\Ann_R(W),\qquad
 \Fitt_R^0(P_v)=(\delta_v\theta).
\end{equation}
The first equality follows from \cite[Theorem~1.8(1)]{DP} and the
cyclicity of $W$. The second is obtained by twisting the Fitting
ideal formula of Greither and Popescu
\cite[Corollary~4.13(2)]{GPpic} and taking $\Gamma$-coinvariants,
as in the calculation following \cite[(10)]{DP}.
Since $P_v$ is finite, $\delta_v\theta$ generates the unit ideal
in $\Q_\ell[G]$. Thus $\theta$ is invertible in $\Q_\ell[G]$.
It follows that the first equality in \eqref{eq:ff-sum} at index
zero is equivalent to
\begin{equation}\label{eq:ff-ann}
 \Ann_R(W)=\langle\delta_v\mid v\in\mathcal V_0\rangle_R .
\end{equation}

Let $\phi$ denote the $q$-power Frobenius on $\mathbb F_{q^c}$.
To keep track of the Frobenius and the degree of a prime
simultaneously, consider the group
\[
 \mathcal L=\{(g,a)\in G\times\Z\mid
                  g|_{\mathbb F_{q^c}}=\phi^a\}.
\]
Choose a lift $g_0\in G$ of $\phi$. Then
$(h,a)\mapsto(g_0^a h,a)$ gives an isomorphism
$H\times\Z\simeq\mathcal L$. For a finite nonempty set
$\mathcal V_0$ of primes outside $S$, put
\[
 \mathcal L'=\langle(\sigma_v,d_v)\mid v\in\mathcal V_0\rangle
            \subseteq\mathcal L .
\]
We claim that, for any fixed $n\geq2$, \eqref{eq:ff-ann} holds for
every $\ell\nmid q$ if and only if $\mathcal L'=\mathcal L$.

For a subgroup $\mathcal D$ of $\mathcal L$, put
$J(\mathcal D)=\langle g-q^{na}\mid (g,a)\in\mathcal D\rangle_R$.
Since $q$ is a unit in $R$, the relations $g=q^{na}$ for a set
of generators of $\mathcal D$ imply all the others by multiplication and
inversion. In particular, $J(\mathcal L')$ is the ideal on the
right of \eqref{eq:ff-ann}. On the other hand, by
\cite[Proposition~3.2]{DP},
\[
 W\simeq\bigl((\Q_\ell/\Z_\ell)(n)\bigr)^\Gamma .
\]
Restriction to the constants identifies $\Gamma$ with the group
topologically generated by the $q^c$-power Frobenius. Thus $W$ is
cyclic of order the $\ell$-part of $q^{nc}-1$, $H$ acts trivially
on $W$ and $g_0$ acts by $q^n$. Consequently,
\[
 \Ann_R(W)=J(\mathcal L)
    =\langle h-1\mid h\in H\rangle_R+(g_0-q^n).
\]
Indeed, $G/H$ is cyclic of order $c$ generated by the image of $g_0$.
Sending this generator to $q^n$ gives
\[
 R/J(\mathcal L)\simeq
 \Z_\ell[G/H]/(g_0H-q^n)\simeq\Z_\ell/(q^{nc}-1).
\]
The quotient therefore has the same order as $W$, which it maps
onto by sending $1$ to a generator of $W$. This proves one implication.

Conversely, suppose that $J(\mathcal L')=J(\mathcal L)$ for every
$\ell\nmid q$. Let $G'$ be the image of $\mathcal L'$ in $G$ and
write
\[
 \mathcal L'\cap(\{1\}\times\Z)=\{1\}\times c'\Z .
\]
Here $c'>0$ since $\mathcal V_0$ is nonempty and $G$ is finite,
and $c\mid c'$ since $\mathcal L'\subseteq\mathcal L$.
We have an isomorphism of $\Z_\ell$-modules
\begin{equation}\label{eq:ff-quotient}
 R/J(\mathcal L')\simeq
       \bigl(\Z_\ell/(q^{nc'}-1)\bigr)^{[G:G']}.
\end{equation}
To see this, first impose the relations defining $J(\mathcal L')$
in $\Z_\ell[G']$. Every $g\in G'$ then becomes a scalar $q^{na}$
for some $(g,a)\in\mathcal L'$, and $q^{nc'}=1$. Conversely, the
assignment $g\mapsto q^{na}\bmod (q^{nc'}-1)$ is well defined, since
any two choices of $a$ differ by a multiple of $c'$. It induces the
inverse of the scalar map from $\Z_\ell/(q^{nc'}-1)$ to this
quotient. Now \eqref{eq:ff-quotient} follows by choosing a basis
of $R$ over $\Z_\ell[G']$ consisting of coset representatives.

Taking orders and multiplying over all $\ell\nmid q$, we obtain
\[
              (q^{nc'}-1)^{[G:G']}=q^{nc}-1,
\]
since both $q^{nc'}-1$ and $q^{nc}-1$ are prime to $q$. As
$q^{nc}-1>1$ and $c\mid c'$, we must have $c'=c$ and $G'=G$.
It follows that $\mathcal L'=\mathcal L$, since the two groups
have the same image and the same kernel under projection to $G$.
This proves the claim.

Since the condition $\mathcal L'=\mathcal L$ is independent of $n$,
any set of primes satisfying \eqref{eq:ff-ann} for one $n\geq2$
and all $\ell\nmid q$ works for every $n\geq2$.
Theorem~\ref{thm:proposed} then gives \eqref{eq:ff-sum} at every
higher index, with the same set of primes.

It remains to determine the least number of primes whose pairs
$(\sigma_v,d_v)$ generate $\mathcal L$. Suppose first that $H\ne1$
and put $s=d(H)$. By the structure theorem for finite abelian
groups, there is a prime $b$ such that
$\dim_{\mathbb F_b}(H/H^b)=s$. Taking the quotient of
$H\times\Z$ by its subgroup of $b$-th powers shows that at least
$s+1$ primes are needed.

Choose generators $h_1,\ldots,h_s$ of $H$. For every sufficiently
large integer $a$ prime to $|H|$, the Chebotarev density theorem
for function fields \cite[Theorem~1]{MS} gives primes outside $S$
with the following Frobenius elements and degrees
\[
 (g_0^a,a),\qquad (g_0^{a+1}h_i,a+1)\quad(1\leq i\leq s).
\]
Indeed, the restriction of each Frobenius element to the constants
is the power of $\phi$ prescribed by the degree. In the quotient
of $\mathcal L$ by the subgroup generated by these pairs, let $x$
be the image of $(g_0,1)$ and $\bar h_i$ the image of $(h_i,0)$.
Then $x^a=1$ and $x^{a+1}\bar h_i=1$, whence $x=\bar h_i^{-1}$
for every $i$. In particular $x^{|H|}=1$, so $x=1$ and all the
$\bar h_i$ are trivial. Thus the $s+1$ pairs generate $\mathcal L$.

Finally, if $H=1$, projection onto the degree identifies $\mathcal L$
with $\Z$. Hence one prime suffices precisely when there is a prime
of degree one outside $S$. Otherwise we may take two primes of
consecutive sufficiently large degrees, again by \cite[Theorem~1]{MS}.
\end{proof}

\subsection{Higher Fitting ideals of minus ray class groups}\label{sec:ray}

We return to the case of a finite abelian CM-extension $K/F$ of a
totally real number field, with Galois group $G$. We conclude this
section with an analogue of the sum formula at $n=1$, in which we
express the higher Fitting ideals of the minus part of the ideal
class group in terms of those of ray class groups. We assume that
$p$ is odd and make no assumption on the cyclotomic $\mu$-invariant.

Put $e_1=(1-j)/2$ and $R_1=e_1\Zp[G]$. For a finite $G$-module $M$
write $M_p^-=e_1(M\otimes_\Z\Zp)$. In this subsection $\mathcal V$
denotes the set of finite primes of $F$ unramified in $K/F$ and
not lying above $p$. For a finite nonempty subset $T$ of $\mathcal V$,
let $\Cl^T(K)$ denote the ray class group of $K$ of modulus the
product of all primes of $K$ above $T$. Put
\[
 A=\Cl(K)_p^-,\qquad P_T=\Cl^T(K)_p^-,\qquad P_v=P_{\{v\}},\qquad
 W=\mu_{p^\infty}(K).
\]
For $v\in\mathcal V$ put $\delta_v=e_1(1-(\Nm v)\sigma_v^{-1})$,
where $\sigma_v$ is the arithmetic Frobenius at $v$. For any finite
prime $u$ of $F$, let $I_u$ and $D_u$ be its inertia and decomposition
groups in $G$, respectively. If $\mu_p\subseteq K$, we view the
Teichm\"uller character $\omega$ as a character of $G$.

\begin{theorem}\label{thm:ray}
If $\mu_p\subseteq K$, assume that
\begin{equation}\label{eq:ray-ram}
 \omega|_{D_u}\ne1\qquad\text{whenever}\qquad p\mid\# I_u .
\end{equation}
If $\mu_p\not\subseteq K$, no further ramification hypothesis is needed.
Let $\varnothing\ne\mathcal V_0\subseteq\mathcal V$ satisfy
\begin{equation}\label{eq:ray-ann}
 \mathfrak a:=\Ann_{R_1}(W)
    =\langle\delta_v\mid v\in\mathcal V_0\rangle_{R_1}.
\end{equation}
Then, for every $r\geq0$, we have
\begin{equation}\label{eq:ray-sum}
 \Fitt_{R_1}^r(A)
   =\sum_{v\in\mathcal V_0}\Fitt_{R_1}^r(P_v)
   =\sum_T\Fitt_{R_1}^r(P_T),
\end{equation}
where $T$ runs through the finite nonempty subsets of $\mathcal V$.
\end{theorem}

Since $\omega(j)=-1$, condition \eqref{eq:ray-ram} holds whenever
$j\in D_u$ at every prime $u$ for which $p\mid\# I_u$.
We also note that one may take $\mathcal V_0=\mathcal V$ in
\eqref{eq:ray-ann}. Indeed, let $J$ be the ideal generated by all
the $\delta_v$. Clearly $J$ annihilates $W$. By Chebotarev and the
closedness of $J$, we have
\[
 e_1(g|_K)=\kappa(g)e_1\pmod J\qquad(g\in G_F).
\]
Thus $R_1/J$ is generated over $\Zp$ by $e_1$ and is annihilated by
all $\kappa(g)-1$ with $g\in G_K$. These elements generate
$(\# W)\Zp$, since $W=((\Qp/\Zp)(1))^{G_K}$. Hence $R_1/J$ has
order at most $\# W$ and maps onto $W$ by sending $e_1$ to a
generator. This proves $J=\mathfrak a$.

\begin{proof}
We first recall the exact sequence of finite $R_1$-modules
\begin{equation}\label{eq:ray-four}
 0\longrightarrow W\longrightarrow\bigoplus_{v\in T}R_1/(\delta_v)
   \longrightarrow P_T\longrightarrow A\longrightarrow0 .
\end{equation}
Indeed, the minus part of $\mathcal O_K^\times\otimes_\Z\Zp$ is $W$,
since $x/j(x)$ is a root of unity for every unit $x$. Reduction at
any prime above $v\in\mathcal V$ is injective on $W$. If the residue
degree at $v$ is $f$, the multiplicative group of the residue field
at a prime above $v$ is cyclic of order $(\Nm v)^f-1$, and $\sigma_v$
acts by raising to the power $\Nm v$. Inducing its $p$-part from
$D_v$ to $G$ and projecting to the minus part gives $R_1/(\delta_v)$.
We thus obtain \eqref{eq:ray-four} from the ray class exact sequence.
Notice that $\delta_v$ is a non-zero-divisor in $R_1$, since
multiplication by the corresponding geometric sum gives
$e_1(1-(\Nm v)^f)$. In particular, for $T=\{v\}$ the surjection
$P_v\to A$ has cyclic kernel.

Write $G=G_p\times\Delta$, where $G_p$ is the Sylow $p$-subgroup of
$G$ and $\Delta$ is its prime-to-$p$ part. By Corollary~\ref{cor:decomp}
and Lemma~\ref{lem:base}, we may prove \eqref{eq:ray-sum} on each
of the local factors $R_\chi=\Zp[\chi][G_p]$ corresponding to the
odd characters $\chi$ of $\Delta$. Suppose first that $W_\chi=0$.
Then $\mathfrak a(\chi)=R_\chi$, so by \eqref{eq:ray-ann} the image
of $\delta_v$ is a unit in $R_\chi$ for some $v\in\mathcal V_0$.
For this $v$, \eqref{eq:ray-four} gives an isomorphism
$P_{v,\chi}\simeq A_\chi$. Since every $P_{T,\chi}$ surjects onto
$A_\chi$, Lemma~\ref{lem:surj} gives \eqref{eq:ray-sum} on this
component. This proves the theorem if $\mu_p\not\subseteq K$.

We may therefore assume that $\mu_p\subseteq K$. Since $\Delta$ has
order prime to $p$, it acts on $W$ via $\omega|_\Delta$. It remains
to consider $\chi=\omega|_\Delta$, in which case
$R_\chi\simeq\Zp[G_p]$.

We claim that $\pd_{R_\chi}(P_{T,\chi})\leq1$. By Atsuta and Kataoka
\cite[Proposition~3.6]{AK}, taking $p$-parts and projecting to the
$\chi$-component gives an exact sequence
\[
 0\longrightarrow P_{T,\chi}\longrightarrow C_\chi
 \longrightarrow\bigoplus_{u\in S'\setminus S_\infty}
 \left(\frac{\Zp[G/I_u]}{(1-\phi_u^{-1}+\# I_u)}\right)_{\!\chi}
 \longrightarrow0 .
\]
Here $C_\chi$ is finite of projective dimension at most one, $S'$ is
an auxiliary set of places of $F$ containing the archimedean and
ramified primes, and $\phi_u$ denotes Frobenius modulo $I_u$. The
$p$-torsion-freeness required in \cite[\S1A]{AK} follows from the
injectivity of reduction on $W$.

If $p\nmid\# I_u$, averaging over $I_u$ shows that $\Zp[G/I_u]$ is
projective over $\Zp[G]$. Multiplication by $1+\# I_u-\phi_u^{-1}$
is injective by the geometric sum argument. Thus the corresponding
summand has projective dimension at most one. Suppose now that
$p\mid\# I_u$. If $\omega|_{I_u}\ne1$, then $\chi$ is nontrivial on
$I_u\cap\Delta$ and $\Zp[G/I_u]_\chi=0$. Otherwise $\omega$ factors
through $G/I_u$ and \eqref{eq:ray-ram} gives $\omega(\phi_u)\ne1$,
since $\phi_u$ generates $D_u/I_u$. The image of the relation in
the residue field of $R_\chi$ is then $1-\omega(\phi_u)^{-1}\ne0$
modulo $p$, so this summand again vanishes. The claim follows from
the exact sequence above.

For the rest of the proof we work over $R_\chi$, omit the projections
and write $F(M)=\Fitt_{R_\chi}^0(M)$. As in the proof of
Theorem~\ref{thm:infinite}, we compare two distinct primes $v,w$.
Forgetting the congruence condition at $w$ gives an exact sequence
\[
 0\longrightarrow R_\chi/(\delta_w)\longrightarrow
 P_{\{v,w\}}\longrightarrow P_v\longrightarrow0 .
\]
Indeed, the projection of the two local terms in \eqref{eq:ray-four}
onto the first induces a surjection modulo the diagonal image of $W$.
Each element of its kernel has a unique representative $(0,y)$,
since reduction at $v$ is injective on $W$.
By Proposition~\ref{prop:CT}, $P_v$ admits a strong quadratic
presentation. Applying Lemma~\ref{lem:alg-mult} and interchanging
$v$ and $w$, we obtain
\[
 \delta_w F(P_v)=F(P_{\{v,w\}})=\delta_v F(P_w).
\]
The equality of the two outer terms also holds when $v=w$.

Now fix $v\in\mathcal V_0$. Since $\delta_v$ is a non-zero-divisor,
$R_\chi/(\delta_v)$ has projective dimension at most one. We may
therefore apply Proposition~\ref{prop:BCG} to \eqref{eq:ray-four}
with $T=\{v\}$. The group $W$ is cyclic, so with the covariant
action $W^\vee\simeq W$ and $F(W^\vee)=\mathfrak a$. Consequently,
by \eqref{eq:ray-ann} and the preceding comparison,
\[
 \delta_v F(A)=\mathfrak a F(P_v)
    =\sum_{w\in\mathcal V_0}\delta_w F(P_v)
    =\delta_v\sum_{w\in\mathcal V_0}F(P_w).
\]
Cancelling $\delta_v$ proves the first equality in \eqref{eq:ray-sum}
at index zero. Each $P_w$ is finite, hence annihilated by a power
of $p$, and has projective dimension at most one over $R_\chi$.
Since the kernels of the surjections $P_w\to A$ are cyclic,
Theorem~\ref{thm:proposed} gives the first equality for all $r\geq1$.
The second follows from Lemma~\ref{lem:surj}, since every $P_T$
surjects onto $A$ and the sum over $T$ includes all singletons.
\end{proof}

We return to the full minus component $R_1$. At index zero,
Theorem~\ref{thm:ray} and the formula of Atsuta and Kataoka
\cite[Theorem~1.1]{AK} give a description of the Fitting ideal
of the ordinary class group in terms of special values at zero.
We first recall the local factors which occur in their formula.

For a finite $R_1$-module $M$, choose an exact sequence
$0\to Y\to P\to M\to0$ of finite $R_1$-modules with $\pd_{R_1}(P)\leq1$.
For example, if $p^aM=0$, we may take $P$ to be free of finite
rank over $R_1/p^aR_1$. The first shift of the Fitting ideal of
$M$ is the fractional ideal
\[
 \Fitt_{R_1}^{[1]}(M)
   =\bigl(\Fitt_{R_1}^0(P)\bigr)^{-1}\Fitt_{R_1}^0(Y)
   \quad\text{in }e_1\Qp[G].
\]
The inverse exists by Corollary~\ref{cor:alg-regular} on the minus
component. The independence of this definition from the choice of
the sequence is due to Kataoka \cite[Theorem~2.6 and
Proposition~2.7]{Ka}. See also \cite[Definition~2.3]{AK}.
We use brackets to distinguish the first shift $\Fitt^{[1]}$ from
the first higher Fitting ideal $\Fitt^1$.

For each finite prime $u$ ramified in $K/F$, let $\widetilde\phi_u$
be a lift to $D_u$ of the arithmetic Frobenius $\phi_u\in D_u/I_u$.
Put
\[
 \nu_u=\sum_{\tau\in I_u}\tau,\qquad
 h_u=1-\frac{\nu_u}{\#I_u}\widetilde\phi_u^{-1}+\nu_u,\qquad
 M_u=e_1\left(\frac{\Zp[G/I_u]}{(1-\phi_u^{-1}+\#I_u)}\right).
\]
Since $\nu_u\tau=\nu_u$ for $\tau\in I_u$, the element $h_u$ is
independent of the lift. Write
\[
 \mathfrak D_{K/F,p}=
  \prod_{u\in S_{\rm ram}\setminus S_\infty}
       \left((e_1h_u)\Fitt_{R_1}^{[1]}(M_u)\right),
 \qquad
 \theta_{K/F}^-=
    \sum_{\substack{\psi\in\widehat G\\\psi(j)=-1}}
       L_{K/F}(\psi^{-1},0)e_\psi .
\]
The empty product is $R_1$. An explicit description of each local
factor in terms of $I_u$ and $D_u$ is given in
\cite[Theorem~1.4]{AK}. Here $L_{K/F}(\psi^{-1},s)$ denotes the
primitive Artin $L$-function. In particular, in forming
$\theta_{K/F}^-\in e_1\Q[G]$ we retain the Euler factors at the
ramified primes at which $\psi$ is unramified.

\begin{corollary}\label{cor:class}
If $\mu_p\subseteq K$, assume \eqref{eq:ray-ram}. Then
\begin{equation}\label{eq:class-initial}
 \Fitt_{R_1}^0(\Cl(K)_p^-)
   =\Ann_{R_1}(\mu_{p^\infty}(K))\,\mathfrak D_{K/F,p}\,\theta_{K/F}^- .
\end{equation}
\end{corollary}
\begin{proof}
Take for $\mathcal V_0$ the set of $v\in\mathcal V$ of residue
characteristic greater than $[K:\Q]+1$. The Chebotarev argument
following \eqref{eq:ray-sum} is unchanged upon omitting finitely
many primes, so \eqref{eq:ray-ann} holds for this choice.
For each such $v$, the residue characteristic is prime to the
order of the group of roots of unity in $K$. Thus no nontrivial
root of unity in $K$ is congruent to $1$ at a prime above $v$.

The minus part of the equivariant Tamagawa number conjecture for
$K/F$ follows from the theorem of Dasgupta, Kakde and Silliman
\cite[Theorem~1 and \S1.1]{DKS}. Applying \cite[Theorem~1.1]{AK}
with $T=\{v\}$ and taking $p$-parts, we obtain
\[
 \Fitt_{R_1}^0(P_v)
    =\mathfrak D_{K/F,p}\,\delta_v\theta_{K/F}^- .
\]
Indeed, on the $\psi$-component the modification at $v$ in
\cite[(1-1)]{AK} multiplies $L_{K/F}(\psi^{-1},0)$ by
$1-(\Nm v)\psi^{-1}(\sigma_v)$, which is the $\psi$-component
of $\delta_v$ for $\psi$ odd. Hence \eqref{eq:ray-sum} at $r=0$
gives
\[
 \Fitt_{R_1}^0(A)
   =\sum_{v\in\mathcal V_0}\Fitt_{R_1}^0(P_v)
   =\biggl(\sum_{v\in\mathcal V_0}R_1\delta_v\biggr)
       \mathfrak D_{K/F,p}\,\theta_{K/F}^- .
\]
The ideal in parentheses is $\Ann_{R_1}(W)$ by \eqref{eq:ray-ann}.
\end{proof}

\appendix
\section{The algebraic higher Coates--Sinnott conjecture \mbox{for Selmer modules}}
\label{sec:selmer}

In this appendix we prove an analogue of the algebraic higher
Coates--Sinnott conjecture for the Selmer modules studied by
Gambheera and Popescu \cite{GaP}. In this formulation we need no
assumption on the cyclotomic $\mu$-invariant.

We retain the notation of \sref{sec:main}, take $S_p\subseteq S$
and first suppose that $\mu_p\subseteq K$. For a finite layer $J$ of $\Kc/K$ let $J_T^\times$
be the subgroup of elements of $J^\times$ congruent to $1$ at every
prime above $T$. Let $Y_{J,S,T}$ be the free abelian group on the
finite primes of $J$ outside $S\cup T$. The divisor map with values
in $Y_{J,S,T}$ gives the presentation
\[
 \Hom_{\Z}(Y_{J,S,T},\Z)\longrightarrow
 \Hom_{\Z}(J_T^\times,\Z)\longrightarrow
 \Sel_S^T(J)\longrightarrow0.
\]
We endow these duals with the covariant action. Put
\[
 U_T=\Sel_S^T(\Kc)_p^-=
   \varprojlim_J(\Sel_S^T(J)\otimes\Zp)^-,\qquad
 N_T=U_T(n-1),\qquad L_T=(N_T)_{\Gm}.
\]
The maps in this limit are induced by restriction of homomorphisms.
For the relation between $U_T$ and the Pontryagin dual of the
corresponding discrete module, see \cite[Proposition~7.10]{GaP}.

For the remainder of the appendix write $D^\dagger=\Hom_{\Zp}(D,\Zp)$
with $(gf)(x)=f(gx)$, so as to distinguish this action from the one
on $\mathcal Y$ in \sref{sec:iw}. We keep the notation $D_T$ and
$Q_{T,n}$ for the local terms. Their definition does not require the
vanishing of $\mu$.

\begin{theorem}[Gambheera--Popescu]\label{thm:sel}
There is an exact sequence of finite $R=\Zp[G]$-modules
\begin{equation}\label{eq:sel}
 0\longrightarrow A_{K,n}^\vee\longrightarrow L_T
 \longrightarrow(D_T^\dagger)_{\Gm}\longrightarrow W_n(K)
 \longrightarrow0.
\end{equation}
The middle terms have projective dimension at most one. Moreover, we have
\[
 \Fitt_{R_n}^0(L_T)=(\Theta_{S,T,K/F}(1-n)).
\]
\end{theorem}
See \cite[\S7.3, Proposition~7.17, Lemmas~7.22--7.23 and (7.25)]{GaP}.
The argument there for a singleton $T$ applies to a finite admissible
set $T$ by taking the direct sum of the local terms. Since $D_T$
is free of finite rank over $\Zp$ and has finite coinvariants,
$(D_T^\dagger)_{\Gm}\simeq Q_{T,n}^\vee$ after fixing a topological
generator of $\Gm$. Indeed, dualizing the endomorphism $\gamma-1$
of $D_T$ gives the same endomorphism on its covariant dual, and the
cokernel of this transpose is $\Ext^1_{\Zp}(Q_{T,n},\Zp)$.

Applying the Pontryagin dual functor to \eqref{eq:sel} therefore gives
\begin{equation}\label{eq:seldual}
 0\longrightarrow  W_n(K)^\vee\longrightarrow Q_{T,n}
 \longrightarrow L_T^\vee\longrightarrow A_{K,n}
 \longrightarrow0.
\end{equation}

By Lemma~\ref{lem:alg-dual}, $L_T^\vee$ has projective dimension at
most one and
\begin{equation}\label{eq:seltrans}
 \Fitt_{R_n}^r(L_T^\vee)=\Fitt_{R_n}^r(L_T)\qquad (r\geq0).
\end{equation}

If $\mu_p\not\subseteq K$, we define $L_T$ by taking
$U=\Gal(K(\mu_p)/K)$-coinvariants of the corresponding module
over $K(\mu_p)$, after twisting. This is the convention of
\sref{sec:twists}. Since $\#U$ is prime to $p$, the norm identifies
invariants and coinvariants. In particular, for a finite module $M$
we have $(M^\vee)_U\simeq(M^\vee)^U\simeq(M_U)^\vee$.
As in Lemma~\ref{lem:descent}, the assertions on the end terms use
only \'etale descent. The description of $Q_{T,n}$ in
\eqref{eq:middle} descends by restriction of the local factors.
Exactness and base change therefore give \eqref{eq:seldual},
\eqref{eq:seltrans} and the formula for $\Fitt_{R_n}^0(L_T)$ over
$K$ as well.

To compare the two formulations, suppose for a moment that $\mu=0$.
Working first over $K(\mu_p)$, we have $U_T\simeq V_T^\dagger$
by \cite[Proposition~7.12]{GaP}. With the covariant action,
$U_T(n-1)\simeq (V_T(n-1))^\dagger$. The same argument with
$\gamma-1$ as for $D_T$ above gives $L_T\simeq P_{T,n}^\vee$,
also after taking $U$-coinvariants when necessary. Hence by
Lemma~\ref{lem:alg-dual}, for every admissible $T$ we have
\[
 \Fitt_{R_n}^r(L_T)=\Fitt_{R_n}^r(P_{T,n})\qquad(r\geq0).
\]

Write $L_v=L_{\{v\}}$ and let $\mathcal V$ denote the set of finite
primes of $F$ outside $S$.

\begin{theorem}\label{thm:selfull}
Let $p$ be odd, $n\geq2$ and $S\supseteq S_\infty\cup S_{\rm ram}\cup S_p$.
Let $\mathcal V_0\subseteq\mathcal V$ be any nonempty set satisfying
\eqref{eq:choose}. Then, without any assumption on $\mu$, for all
$r\geq0$ we have
\begin{equation}\label{eq:selfull}
 \Fitt_{R_n}^r(A_{K,n})
  =\sum_{v\in\mathcal V_0}\Fitt_{R_n}^r(L_v)
  =\sum_{v\in\mathcal V}\Fitt_{R_n}^r(L_v)
  =\sum_T\Fitt_{R_n}^r(L_T).
\end{equation}
\end{theorem}
\begin{proof}
The refined Coates--Sinnott equality of Gambheera and Popescu
\cite[Theorem~7.16]{GaP} holds without the vanishing of $\mu$.
Using \eqref{eq:choose}, Theorem~\ref{thm:sel} and \eqref{eq:seltrans},
we obtain
\[
 \begin{aligned}
 \Fitt_{R_n}^0(A_{K,n})
   &= e_n C_K\,\Theta_{S,K/F}(1-n)\\
   &= \sum_{v\in\mathcal V_0}R_n\,\Theta_{S,\{v\},K/F}(1-n)
    = \sum_{v\in\mathcal V_0}\Fitt_{R_n}^0(L_v^\vee).
 \end{aligned}
\]
For $T=\{v\}$ the kernel of $L_v^\vee\twoheadrightarrow A_{K,n}$
in \eqref{eq:seldual} is a quotient of
$Q_{\{v\},n}\simeq R_n/\delta_{v,K/F}(1-n)R_n$, hence is cyclic.
Each $L_v^\vee$ is finite of projective dimension at most one over
$R_n$ and vanishes after inverting $p$. Theorem~\ref{thm:proposed}
gives the same equality at every higher index. By \eqref{eq:seltrans}
we can replace $L_v^\vee$ by $L_v$.

Finally, for every admissible $T$, the surjection in
\eqref{eq:seldual} and Lemma~\ref{lem:surj} give
\[
 \Fitt_{R_n}^r(L_T)=\Fitt_{R_n}^r(L_T^\vee)
               \subseteq\Fitt_{R_n}^r(A_{K,n}).
\]
Since the sum over all $T$ contains the sum over
$v\in\mathcal V_0$, this proves \eqref{eq:selfull}.
\end{proof}





\end{document}